\documentclass[11pt]{amsart}
\usepackage{amsmath,amssymb,amsthm,mathtools}
\usepackage[margin=1.15in]{geometry}
\usepackage{tikz}
\usetikzlibrary{arrows.meta}
\usepackage[colorlinks=true,linkcolor=blue,citecolor=blue]{hyperref}
\newtheorem{theorem}{Theorem}[section]
\newtheorem{lemma}[theorem]{Lemma}
\newtheorem{corollary}[theorem]{Corollary}

\theoremstyle{definition}
\newtheorem{definition}[theorem]{Definition}
\newtheorem{example}[theorem]{Example}
\theoremstyle{remark}
\newtheorem{remark}[theorem]{Remark}
\newcommand{\F}{\mathbb F}
\newcommand{\CRL}{\mathcal R}
\newcommand{\ord}{\operatorname{ord}}
\newcommand{\lcm}{\operatorname{lcm}}
\newcommand{\WX}{\mathbin{\divideontimes}}
\newcommand{\GL}{\operatorname{GL}}
\title[Cycle representatives of affine permutations]{Explicit cycle representatives of affine permutations over finite fields and applications to cascaded feedback shift registers}
\author{Qiang Wang}
\address{School of Mathematics and Statistics, Carleton University, Ottawa, Ontario, Canada}
\email{wang@math.carleton.ca}
\begin{document}
\begin{abstract}
We construct explicit cycle representatives, together with their corresponding cycle lengths, for arbitrary affine permutations of finite-dimensional vector spaces over finite fields. This answers Problem 6.1 of Bors, Maghsoudi and Wang on cascaded feedback shift registers. Starting from the established primary-block reduction for affine cycle types, we exploit the multiplicative structure of truncated polynomial rings. For linear primary blocks, a suitable ring parameter separates the action into multiplication on the coefficient field and on the principal unit group. For fixed-point-free affine blocks, increasing the truncation exponent by one converts the affine action into multiplication on a principal unit group. An explicit decomposition of principal units into cyclic factors provides representatives in both cases. We combine the local lists through a representative-level refinement of the Wei--Xu product and apply the resulting formulas to cascaded feedback shift registers with a linear second register. In particular, for de Bruijn cascades, our construction supplements known cycle-type formulas with explicit cycle representatives.
\end{abstract}
\maketitle

\section{Introduction}
The cycle structure of a permutation of a finite vector space is of interest in finite field theory, permutation group theory and the study of feedback shift registers (FSRs). In the latter setting, cycle lengths determine the periods of state sequences, while cycle representatives provide initial states for the individual cycles. Knowing the number of cycles of each length does not, in general, specify an initial state for each cycle. We address this representative problem for affine permutations over finite fields.

Cascaded FSRs provide a natural motivation for this problem. Green and Dimond \cite{GD} introduced cascaded connections of FSRs, and Mykkeltveit, Siu and Tong \cite{MST} studied their cycle structures. Subsequent investigations of Grain-like structures, in which a primitive linear FSR feeds a nonlinear FSR, focused on the possible periods of the resulting sequences \cite{HG,WZZF,YZX,ZL}. Cascades in which a nonlinear FSR feeds a linear FSR were studied by Chang, Gong and Wang \cite{CGW}, including the case where the first register generates a de Bruijn sequence. Their linear algebraic approach determines cycle structures and allows initial states to be obtained by solving systems of linear equations.

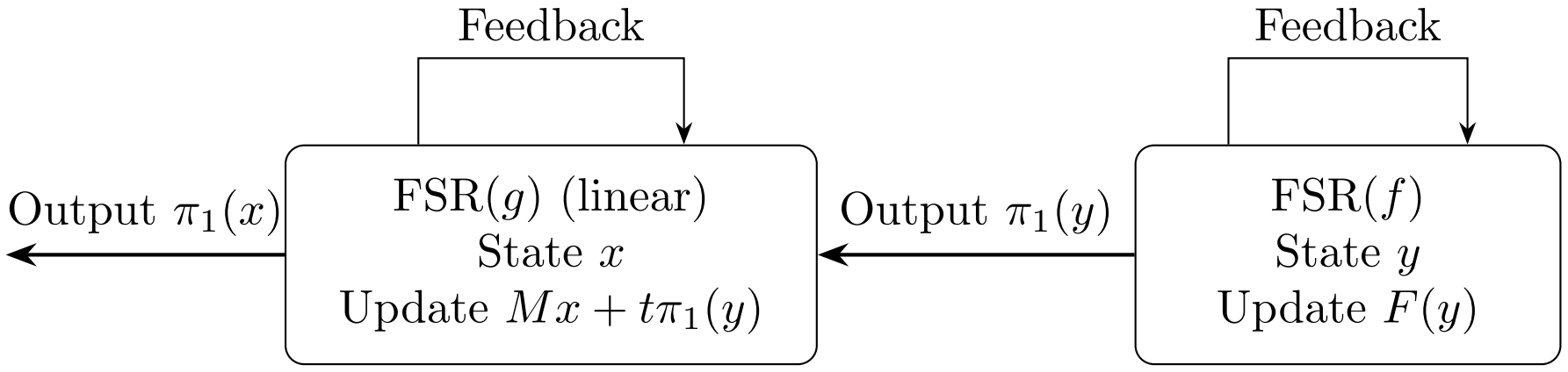
\begin{figure}[htbp]
\centering
\begin{tikzpicture}[>=Stealth, font=\small, every node/.style={align=center}]
\node[draw, rounded corners, minimum width=4.0cm, minimum height=1.65cm] (down) at (0,0) {$\operatorname{FSR}(g)$ (linear)\\State $x$\\Update $Mx+t\pi_1(y)$};
\node[draw, rounded corners, minimum width=3.2cm, minimum height=1.65cm] (up) at (6,0) {$\operatorname{FSR}(f)$\\State $y$\\Update $F(y)$};
\draw[->,thick] (up.west) -- node[above]{Output $\pi_1(y)$} (down.east);
\draw[->,thick] (down.west) -- ++(-2.1,0) node[above,midway]{Output $\pi_1(x)$};
\draw[->] ([xshift=-1cm]down.north) -- ++(0,0.65) -| ([xshift=1cm]down.north);
\draw[->] ([xshift=-0.9cm]up.north) -- ++(0,0.65) -| ([xshift=0.9cm]up.north);
\node[above] at ([yshift=0.65cm]down.north) {Feedback};
\node[above] at ([yshift=0.65cm]up.north) {Feedback};
\end{tikzpicture}
\caption{The cascaded connection $\operatorname{FSR}(f;g)$ of $\operatorname{FSR}(f)$ into the linear register $\operatorname{FSR}(g)$. The first register evolves independently; its output enters the last coordinate of the update of the second register, where $t=(0,\ldots,0,1)^T$. The output of the second register is its first coordinate $\pi_1(x)$. The feedback loops indicate the internal state updates of the two registers.}
\label{fig:cascade}
\end{figure}

Following \cite[Definition 2.1]{BMW}, we denote the cascaded connection of $\operatorname{FSR}(f)$ into $\operatorname{FSR}(g)$ by $\operatorname{FSR}(f;g)$. The first register evolves independently, and its output is fed into the second register. Figure~\ref{fig:cascade} illustrates a cascade of two binary FSRs with a linear second register, a configuration that naturally leads to the study of affine permutations over finite fields.

Write a combined state as $(x,y)$, where $x$ and $y$ are the states of the second and first registers, respectively. Suppose that $a$ is a state of the first register with cycle length $\ell$. After $\ell$ cascade steps, the first register returns to $a$, and the second register undergoes a permutation determined by the successive outputs of the first register. This permutation is the forward cycle product associated with the cycle containing $a$, based at $a$ (see \cite[Definition 2.7]{BMW}). Every cascade cycle whose first-register states lie on this cycle meets the set of states $(x,a)$. Thus the cycles of the forward cycle product determine the corresponding cascade cycles.

Bors, Maghsoudi and Wang \cite{BMW} describe this reduction using imprimitive wreath products. When the second register is linear, each of its updates along a prescribed cycle of the first register is an affine permutation. The forward cycle product, being a composition of these updates, is therefore affine. Motivated by this observation, Problem 6.1 of \cite{BMW} asks for an explicit set of cycle representatives of the permutation
\begin{equation}\label{eq:affine}
 A(x)=Mx+v,\qquad M\in\GL_m(q),\quad v\in\F_q^m,
\end{equation}
ideally together with the length of each represented cycle. We solve this problem for every prime power $q$.

We use the terminology of cycle representative--length lists from \cite{BMW,BPW}.
\begin{definition}
A cycle representative--length list (CRL-list) of a permutation $F$ of a finite set is a set $\CRL(F)$ of pairs $(a,\ell)$ such that each cycle is represented by exactly one pair $(a,\ell)$, where $a$ belongs to that cycle and $\ell$ is its length.
\end{definition}
For example, the permutation $x\mapsto x+2$ of $\F_5$ has the CRL-list $\{(0,5)\}$, while $x\mapsto -x$ has the CRL-list $\{(0,1),(1,2),(2,2)\}$. Although the choice of representatives is not unique, the number of representatives of each length is independent of their choice. The sum of the lengths in a CRL-list equals the size of the underlying set.

Throughout, $F^r$ denotes the $r$-fold iterate of a permutation $F$, with $F^0=\operatorname{id}$. If $C:S\to S'$ is a bijection and $F'=C\circ F\circ C^{-1}$, then $(F')^r(C(a))=C(F^r(a))$ for every nonnegative integer $r$. Hence a CRL-list of $F'$ is obtained from one of $F$ by replacing each pair $(a,\ell)$ with $(C(a),\ell)$. We use this observation to transport cycle representatives between different coordinate systems.

The cycle types of affine permutations of finite vector spaces were determined by Fripertinger \cite{Frip} and subsequently described in polynomial quotient-ring form by Bors and Wang \cite[Section 2]{BW}. In particular, \cite[Proposition 2.1]{BW} gives the cycle lengths and multiplicities on primary cyclic modules. Bors, Panario and Wang \cite[Section 2.3]{BPW} also construct CRL-lists for affine maps of finite cyclic groups. Our contribution is to construct explicit CRL-lists for arbitrary affine permutations of finite-dimensional vector spaces, refining the established cycle-type formulas by specifying exactly one representative of each cycle.

The main idea is to exploit the multiplicative structure of polynomial quotient rings. For a commutative ring $R$ with identity, write $R^\times$ for its group of units. If $g\in R^\times$, the cycles of multiplication by $g$ on $R^\times$ are the cosets of the cyclic subgroup $\langle g\rangle$. Their common length is the order of $g$. To find representatives, however, one needs a set containing exactly one element of each coset. We obtain such sets by choosing generators of the unit groups that are compatible with the permutation under consideration.

The elementary divisors of $M$ first reduce \eqref{eq:affine} to affine maps on primary cyclic modules $\F_q[X]/(P^e)$. A block with a fixed point is conjugate to multiplication by $X$. A block without a fixed point can occur only when $P=X-1$; after scaling, its action becomes $f\mapsto(1+Y)f+1$, where $Y=X-1$.

For a linear block, we separate zero and partition the nonzero states according to the exact power of $P$ dividing them. Each part is identified with the unit group of a quotient ring $R_k=\F_q[X]/(P^k)$. We choose a coefficient field $E_k$ and a parameter $T_k$ such that $X=\alpha_k(1+T_k)$ with $\alpha_k\in E_k^\times$. The two factors have relatively prime orders. We use the cyclic structure of $E_k^\times$ for the coefficient-field factor and an explicit decomposition into cyclic groups in which $\langle1+T_k\rangle$ is a direct factor. Setting the exponent of this factor to zero and varying the remaining exponents independently gives a unique representative of each principal-unit cycle.

For a fixed-point-free affine block, the bijection $f\mapsto1+Yf$ identifies the state space modulo $Y^e$ with the principal units modulo $Y^{e+1}$ and transforms the affine action into multiplication by $1+Y$. The same principal-unit construction therefore applies to both types of blocks.

Finally, we combine the local CRL-lists using the relative phases of the component cycles and the least common multiples of their lengths. At the level of cycle types, this is the Wei--Xu product \cite[Definition 2.2]{WeiXu}, used in \cite[Eq.~(1)]{BMW}. Retaining the relative phases supplies the representative information that the cycle-type product does not record. Transforming the resulting representatives back to the original vector coordinates gives a CRL-list for \eqref{eq:affine}. The new ingredient is the explicit construction of the local lists, rather than the established rule for combining cycle types. Applied to forward cycle products, these formulas provide initial states for cascaded FSRs with a linear second register and, in particular, supplement the known cycle-type formulas for de Bruijn cascades.

Section 2 gives the primary reduction and affine normal forms. Section 3 develops the parametrization of principal units. Sections 4 and 5 construct CRL-lists for linear and fixed-point-free affine blocks, respectively. Section 6 combines these lists to solve the general affine problem, and Section 7 applies the construction to cascaded FSRs.

\section{Primary reduction and affine normal forms}
Throughout, let $q=p^s$, where $p$ is prime, and let $V=\F_q^m$. Recall that the affine permutation under consideration is $A(x)=Mx+v$, as in \eqref{eq:affine}. We first decompose its linear part $M$ and then determine how the translation vector $v$ transforms under the same change of coordinates.

This reduction replaces the matrix action by multiplication in polynomial quotient rings. Translating a fixed point to the origin, whenever one exists, then reduces the affine action to a linear action. Only blocks associated with the eigenvalue $1$ can obstruct this step. The representative problem therefore separates into the linear and fixed-point-free cases treated later.

Regard $V$ as an $\F_q[X]$-module by defining
\[
 g(X)\cdot x=g(M)x,\qquad g(X)\in\F_q[X],\quad x\in V.
\]
In particular, $X\cdot x=Mx$. This module structure is defined using $M$, not the affine permutation $A$. Thus $A(x)=X\cdot x+v$, and $A$ need not be a module homomorphism.

Here $g(M)$ denotes $\sum_j g_jM^j$ when $g(X)=\sum_j g_jX^j$. The identity $(gh)(M)=g(M)h(M)$ ensures compatibility with polynomial multiplication. A cyclic submodule generated by a vector $u$ consists of all $g(M)u$. If $D$ is the monic polynomial of least degree with $D(M)u=0$, polynomial division shows that $g(M)u=0$ exactly when $D$ divides $g$. Hence this cyclic submodule is identified with $\F_q[X]/(D)$ by sending the residue of $g$ to $g(M)u$.

Recall that $\F_q[X]/(D)$ consists of polynomial remainders of degree less than $\deg D$, with addition and multiplication followed by reduction modulo $D$. In particular its dimension over $\F_q$ is $\deg D$. The rational canonical form theorem decomposes a vector space into cyclic submodules of the above kind. Factoring each corresponding polynomial $D$ into powers of distinct monic irreducibles and applying the polynomial Chinese remainder theorem gives the elementary divisor decomposition used below. The isomorphism is given by reduction modulo the pairwise coprime irreducible powers.

The elementary divisor decomposition, used for affine cycle types in \cite[Section 2]{BW}, gives an $\F_q[X]$-module isomorphism
\begin{equation}\label{eq:decomp}
 \Phi:V\longrightarrow\bigoplus_{i=1}^t R_i,\qquad R_i=\F_q[X]/(P_i^{e_i}),
\end{equation}
where the $P_i$ are monic irreducible polynomials, not necessarily distinct, and $e_i\geq1$. Since $M$ is invertible, none of the $P_i$ equals $X$. On each $R_i$, the action of $X$ is multiplication by its residue class modulo $P_i^{e_i}$.

For $x\in V$, write $\Phi(x)=(f_1,\ldots,f_t)$ and $\Phi(v)=(b_1,\ldots,b_t)$. Since $\Phi$ is a module isomorphism,
\[
 \Phi(Mx)=\Phi(X\cdot x)=X\cdot\Phi(x)=(Xf_1,\ldots,Xf_t).
\]
Moreover, $\Phi$ is $\F_q$-linear, so
\begin{align*}
 \Phi(A(x))&=\Phi(Mx+v)\\
 &=\Phi(Mx)+\Phi(v)\\
 &=(Xf_1+b_1,\ldots,Xf_t+b_t).
\end{align*}
Consequently, $\Phi\circ A\circ\Phi^{-1}=A_1\times\cdots\times A_t$, where
\begin{equation}\label{eq:block}
 A_i:R_i\longrightarrow R_i,\qquad A_i(f)=Xf+b_i\pmod{P_i^{e_i}}.
\end{equation}
Thus the linear part acts by componentwise multiplication by $X$, and the translation acts by componentwise addition of $b_i$. The isomorphism $\Phi$ can be obtained from a rational canonical basis followed by the Chinese remainder decomposition of its invariant factors.

For a concrete illustration, over $\F_3$ take
\[
 M=\begin{pmatrix}0&2\\1&0\end{pmatrix},\qquad v=\binom{1}{2}.
\]
The polynomial $P=X^2+1$ is irreducible over $\F_3$. The map $\Phi(a,b)=a+bX\pmod P$ identifies $\F_3^2$ with $\F_3[X]/(P)$. Indeed, $X(a+bX)=2b+aX$, which corresponds to $M(a,b)^T$. In contrast, the affine map corresponds to $f\mapsto Xf+1+2X$. For instance, the zero vector is sent to zero by $M$, but to $v$ by $A$. This illustrates the distinction between the linear and affine actions under the module decomposition.

It therefore suffices to construct CRL-lists for the individual affine primary blocks and then combine them. The following lemma shows that each such block can be reduced to one of two canonical forms. The first is multiplication by $X$ (when a fixed point exists), and the second is a fixed-point-free affine map on an $(X-1)$-primary block.

The distinction between these cases already occurs in \cite[Proposition 2.1]{BW}, following \cite{Frip}. We record it here in terms of explicit conjugating bijections, because the transport of representatives, rather than just preservation of cycle lengths, is needed for our construction.

\begin{lemma}\label{lem:normal}
Let $R=\F_q[X]/(P^e)$, with $P\ne X$ irreducible, and let $A_b(f)=Xf+b$. If $P\ne X-1$, or if $P=X-1$ and $b\in PR$, choose $w\in R$ with $(X-1)w=-b$. Then $f\mapsto f+w$ conjugates multiplication by $X$ to $A_b$. Otherwise $P=X-1$ and $b$ is a unit; in this case $f\mapsto bf$ conjugates $U_e(f)=Xf+1$ to $A_b$.
\end{lemma}
\begin{proof}
A residue $g$ modulo $P^e$ is a unit (has a multiplicative inverse) precisely when $P$ does not divide $g$. Indeed, in that case the Euclidean algorithm gives polynomials $u,z$ with $ug+zP^e=1$. Conversely, a multiple of $P$ cannot have an inverse, as reduction modulo $P$ shows.

A fixed point $w$ of $A_b$ satisfies $Xw+b=w$, or equivalently $(X-1)w=-b$. If $P\ne X-1$, the element $X-1$ is a unit and $w=-(X-1)^{-1}b$ is a solution. If $P=X-1$, the equation is solvable exactly when $b\in PR$, by the definition of the ideal $PR=\{Pg:g\in R\}$. In either case let $C(f)=f+w$, a bijection with inverse $f\mapsto f-w$. Then
\[
 A_b(C(f))=X(f+w)+b=Xf+w=C(Xf).
\]
Thus $A_b=C\circ L\circ C^{-1}$ for $L(f)=Xf$.

In the remaining case $P=X-1$ and $b\notin PR$, so there is no fixed point and $b$ is a unit. Set $C(f)=bf$; its inverse is multiplication by $b^{-1}$. We have
\[
 A_b(C(f))=Xbf+b=b(Xf+1)=C(U_e(f)).
\]
This gives the second conjugacy.
\end{proof}

Lemma~\ref{lem:normal} reduces the construction for an arbitrary translation $b$ to the construction for a canonical map. In the fixed-point case, if $(a,\ell)$ represents a cycle of $L$, then $(a+w,\ell)$ represents the corresponding cycle of $A_b$. In the fixed-point-free case the corresponding pair is $(ba,\ell)$ for a pair $(a,\ell)$ of $U_e$. It therefore suffices to solve the two canonical problems treated in Sections 4 and 5.

For example, on $\F_5[X]/(X-2)\cong\F_5$, the map $A_1(f)=2f+1$ has fixed point $w=4$, obtained by solving $2w+1=w$. Multiplication by $2$ has the CRL-list $\{(0,1),(1,4)\}$, since its nonzero elements form the cycle $1\mapsto2\mapsto4\mapsto3\mapsto1$. By Lemma~\ref{lem:normal}, adding $w=4$ to each representative gives the CRL-list of $A_1$:
\[
 \{(0+4,1),(1+4,4)\}=\{(4,1),(0,4)\},
\]
where the additions are performed in $\F_5$.

By contrast, on $\F_5[X]/(X-1)\cong\F_5$, the map $A_2(f)=f+2$ has no fixed point. Let $U_1(f)=f+1$ and let $S(f)=2f$. Since $S$ is a bijection and
\[
 S(U_1(f))=2(f+1)=2f+2=A_2(S(f)),
\]
we have $A_2=S\circ U_1\circ S^{-1}$, as in the second case of Lemma~\ref{lem:normal}. The permutation $U_1$ has a single cycle $0\mapsto1\mapsto2\mapsto3\mapsto4\mapsto0$, so its CRL-list is $\{(0,5)\}$. Scaling the representative by $2$ gives the CRL-list $\{(2\cdot0,5)\}=\{(0,5)\}$ for $A_2$.

\section{Principal units and explicit transversals}
The decomposition of principal units in truncated polynomial rings into cyclic factors is classical. We give a self-contained proof with explicit generators chosen so that the cyclic subgroup governing the permutation is a direct factor. The remaining factors then provide the required cycle representatives.
Let $E$ be a finite field of order $p^h$, let $k\geq1$, and put $S_k=E[T]/(T^k)$. Fix an $\F_p$-basis $1=\beta_1,\beta_2,\ldots,\beta_h$ of $E$. For $1\leq j<k$ with $p\nmid j$, define
\[
 a_j(k)=\min\{a\geq0:jp^a\geq k\}.
\]
Every element of $S_k$ can be written uniquely as
\[
 u=u_0+u_1T+\cdots+u_{k-1}T^{k-1},\qquad u_i\in E.
\]
The relation $T^k=0$ is the reason for the term \emph{truncated polynomial ring}. An element is a unit (that is, multiplicatively invertible) if and only if $u_0\ne0$. Indeed, if $u_0=0$, then $u^k=0$, so $u$ cannot be invertible. If $u_0\ne0$, we can write $u=u_0(1+z)$ with $z\in TS_k$. Since $z^k=0$, the finite geometric series gives
\[
 (1+z)^{-1}=\sum_{r=0}^{k-1}(-z)^r.
\]
Thus $u$ is invertible.

The units whose constant coefficient is $1$ are called \emph{principal units}, since they are precisely the units congruent to $1$ modulo the maximal ideal $TS_k$. They form the set
\[
 1+TS_k=\{1+u_1T+\cdots+u_{k-1}T^{k-1}:u_i\in E\}.
\]
This set is a subgroup of the multiplicative group $S_k^\times$: it contains $1$, and for $f,g\in TS_k$,
\[
 (1+f)(1+g)=1+(f+g+fg)\in1+TS_k.
\]
Furthermore, the geometric series above shows that $(1+f)^{-1}\in1+TS_k$. We call this subgroup the \emph{group of principal units}. Its order is $|E|^{k-1}$, since each of the $k-1$ nonconstant coefficients can be chosen independently from $E$.

Every unit $u$ has a unique factorization $u=u_0(1+z)$ with $u_0\in E^\times$ and $z\in TS_k$. Since the ring is commutative and $E^\times\cap(1+TS_k)=\{1\}$, this gives the internal direct product
\[
 S_k^\times=E^\times\times(1+TS_k).
\]
The first factor is cyclic of order $|E|-1=p^h-1$, which is coprime to $p$, whereas the second is an abelian $p$-group of order $p^{h(k-1)}$. This separates the two parts of the multiplicative group according to their orders. In Section~4 we will use this separation to construct cycle representatives for linear primary blocks. The following lemma provides explicit cyclic coordinates for the group of principal units, which will also be used for the fixed-point-free affine blocks in Section~5.

Our immediate objective is to construct one representative from each cycle of the permutation $u\mapsto(1+T)u$ on $G=1+TS_k$. Since $u$ is invertible, its orbit is exactly the coset $uH$, where $H=\langle1+T\rangle$. Here a coset of a subgroup $H$ in a group $G$ is a set $gH=\{gh:h\in H\}$, and a transversal is a subset containing exactly one element from each coset. Knowing the order of $1+T$ determines the cycle lengths and the number of cycles, but does not specify their representatives.

This particular permutation is relevant to both kinds of primary blocks introduced in Section~2. In the linear case, Lemma~\ref{lem:parameter} will show that $R_k=\F_q[X]/(P^k)$ is isomorphic to a truncated polynomial ring over a coefficient field $E_k$. By choosing a suitable ring parameter $T_k$, we can express $X$ as
\[
 X=\alpha_k(1+T_k),
\]
where $\alpha_k\in E_k^\times$ and $1+T_k$ belongs to the group of principal units. Multiplication by $\alpha_k$ can be studied using the cyclic group $E_k^\times$, while multiplication by $1+T_k$ can be studied using the principal unit decomposition developed in this section. In the fixed-point-free affine case, the map $f\mapsto1+Yf$ will convert $f\mapsto(1+Y)f+1$ into multiplication by $1+Y$ on principal units modulo $Y^{e+1}$. Thus the same transversal construction solves the problem for principal units in both cases.

An abstract decomposition of $G$ into cyclic groups does not, by itself, identify polynomial generators or specify the position of $H$ among the factors. Instead, for $k\geq2$, we seek an explicit internal direct product $G=H\times K$, with generators for $K$ given in polynomial form. Every element of $G$ can then be written uniquely as $hB$ with $h\in H$ and $B\in K$. Multiplication by $1+T$ changes only the $H$-coordinate, so setting that coordinate to the identity selects exactly one representative from each cycle. The following lemma constructs such a decomposition: because $\beta_1=1$, the generator indexed by $(j,i)=(1,1)$ is exactly $1+T$. Setting its exponent to zero and varying all remaining exponents gives the desired transversal. For $k=1$, both the group and its transversal are $\{1\}$.

The choice of generators of the form $1+\beta_iT^j$ is motivated by the characteristic-$p$ power identity. Taking a $p$th power moves the first nonconstant term from degree $j$ to degree $jp$, provided $jp<k$. Repeated powers therefore account for all degrees $jp^r$ arising from the same starting degree $j$ not divisible by $p$. Thus separate generators at degrees divisible by $p$ are not required. The basis elements $\beta_i$ account for the independent coefficient directions at each starting degree. This motivates both the restriction $p\nmid j$ and the exponent bounds in the following lemma.

The number $a_j(k)$ counts the degrees $j,jp,jp^2,\ldots$ strictly below $k$. For example, for $p=2$ and $k=6$, the possible starting indices are $1,3,5$; their chains are $(1,2,4)$, $(3)$ and $(5)$. This partitions the degrees $1$ through $5$.

\begin{lemma}\label{lem:units}
Let $p$ be a prime, let $E=\F_{p^h}$ with $h\geq1$, and let $k\geq1$ be an integer. Put $S_k=E[T]/(T^k)$ and fix an $\F_p$-basis $1=\beta_1,\beta_2,\ldots,\beta_h$ of $E$. For each integer $j$ satisfying $1\leq j<k$ and $p\nmid j$, define
\[
 a_j(k)=\min\{a\in\mathbb Z_{\geq0}:jp^a\geq k\}.
\]
Then every element of the group of principal units $1+TS_k$ has a unique expression
\begin{equation}\label{eq:units}
 \prod_{\substack{1\leq j<k\\p\nmid j}}\prod_{i=1}^h(1+\beta_iT^j)^{c_{j,i}},\qquad 0\leq c_{j,i}<p^{a_j(k)},
\end{equation}
where the exponents $c_{j,i}$ are integers. Moreover, each generator $1+\beta_iT^j$ has multiplicative order $p^{a_j(k)}$, and we have the internal direct product decomposition
\[
 1+TS_k=\prod_{\substack{1\leq j<k\\p\nmid j}}\prod_{i=1}^h\langle1+\beta_iT^j\rangle.
\]
For $k=1$, the group of principal units is $\{1\}$, and the empty product in \eqref{eq:units} represents its unique element $1$.
\end{lemma}
\begin{proof}
For $k=1$, the group of principal units is $\{1\}$, and the empty product equals $1$. Assume that $k\geq2$. Since $S_k$ has characteristic $p$, we have
\[
 (1+\beta_iT^j)^{p^r}=1+\beta_i^{p^r}T^{jp^r}\qquad(r\geq0).
\]
As $\beta_i\ne0$, this expression equals $1$ if and only if $jp^r\geq k$. By the definition of $a_j(k)$, the multiplicative order of $1+\beta_iT^j$ is therefore exactly $p^{a_j(k)}$. Consequently, multiplication of the factors in \eqref{eq:units} defines a group homomorphism
\[
 \varphi:\prod_{\substack{1\leq j<k\\p\nmid j}}\prod_{i=1}^h
 \mathbb Z/p^{a_j(k)}\mathbb Z\longrightarrow 1+TS_k.
\]

To prove injectivity, suppose that the product in \eqref{eq:units} equals $1$ with at least one nonzero exponent. Write each exponent in base $p$ as
\[
 c_{j,i}=\sum_{r=0}^{a_j(k)-1}c_{j,i,r}p^r,
 \qquad 0\leq c_{j,i,r}<p.
\]
Then
\[
 (1+\beta_iT^j)^{c_{j,i}}
 =\prod_{r=0}^{a_j(k)-1}(1+\beta_i^{p^r}T^{jp^r})^{c_{j,i,r}}.
\]
Let $D=jp^r$ be the smallest degree for which some digit $c_{j,i,r}$ is nonzero. The pair $(j,r)$ is uniquely determined by $D$, since $p\nmid j$. Moreover, $D<k$ by the definition of $a_j(k)$. Every nonconstant term in the expanded factors has degree at least $D$, so products of two or more such terms cannot contribute to the coefficient of $T^D$. Regarding the digits as elements of $\F_p$, this coefficient is
\[
 \sum_{i=1}^h c_{j,i,r}\beta_i^{p^r}
 =\left(\sum_{i=1}^h c_{j,i,r}\beta_i\right)^{p^r}\ne0,
\]
where the inequality follows from the linear independence of the $\beta_i$ over $\F_p$ and the choice of $D$. This contradicts the assumption that the product equals $1$ in $S_k$. Hence $\varphi$ is injective.

Finally, every integer $n$ with $1\leq n<k$ has a unique expression $n=jp^r$ with $p\nmid j$ and $0\leq r<a_j(k)$. Thus
\[
 \sum_{\substack{1\leq j<k\\p\nmid j}}a_j(k)=k-1.
\]
The domain of $\varphi$ therefore has cardinality $p^{h(k-1)}$, which equals $|1+TS_k|$, since every principal unit is uniquely of the form $1+b_1T+\cdots+b_{k-1}T^{k-1}$ with $b_i\in E$. Hence $\varphi$ is also surjective. Its bijectivity gives both the unique expression in \eqref{eq:units} and the asserted internal direct product decomposition.
\end{proof}

The decomposition in Lemma~\ref{lem:units} yields a transversal for the cycles of multiplication by $1+T$. For $k\geq2$, the choice $\beta_1=1$ ensures that the generator indexed by $(j,i)=(1,1)$ in Lemma~\ref{lem:units} is precisely $1+T$. Under multiplication by $1+T$, the exponent $c_{1,1}$ increases by one modulo $p^{a_1(k)}$, while all other exponents remain unchanged. Hence two principal units belong to the same cycle if and only if their exponents agree for every pair $(j,i)\ne(1,1)$. Each cycle contains exactly one element for which $c_{1,1}=0$. To select that element, we omit the factor indexed by $(1,1)$, rather than allowing its exponent to vary. This explains the restriction $(j,i)\ne(1,1)$ in the following definition.

Define the following family of principal units modulo $T^k$:
\begin{equation}\label{eq:B}
 \mathcal B_k(E)=\left\{\prod_{\substack{1\leq j<k,\ p\nmid j\\1\leq i\leq h,\ (j,i)\ne(1,1)}}(1+\beta_iT^j)^{c_{j,i}}:0\leq c_{j,i}<p^{a_j(k)}\right\}.
\end{equation}

For $k=1$, the product in \eqref{eq:B} is empty, so $\mathcal B_1(E)=\{1\}$. Define
\[
 \lambda(k)=\min\{a\geq0:p^a\geq k\}.
\]
For $k\geq2$, the omitted generator is $1+T$, and $a_1(k)=\lambda(k)$. By Lemma~\ref{lem:units}, every element $u\in1+TS_k$ can be written uniquely as
\begin{equation}\label{eq:principal-unique}
 u=(1+T)^c B,\qquad 0\leq c<p^{\lambda(k)},\quad B\in\mathcal B_k(E).
\end{equation}
This also holds for $k=1$, since $T=0$ in $S_1$ and $\lambda(1)=0$.

Put $G=1+TS_k$ and $H=\langle1+T\rangle$. Recall that a transversal of $H$ in $G$ is a subset of $G$ containing exactly one representative from each coset of $H$. For any $u\in G$, the existence of the representation in \eqref{eq:principal-unique} gives $u=(1+T)^cB$ for some $B\in\mathcal B_k(E)$ and $0\leq c<p^{\lambda(k)}$. Since $(1+T)^c\in H$ and $G$ is abelian, we have
\[
 uH=B(1+T)^cH=BH,
\]
where the last equality follows from $hH=H$ for every $h\in H$. Thus every coset of $H$ contains at least one element of $\mathcal B_k(E)$.

Now suppose that $B_1,B_2\in\mathcal B_k(E)$ satisfy $B_1H=B_2H$. Then $B_1=(1+T)^cB_2$ for some $0\leq c<p^{\lambda(k)}$. Comparing the two representations
\[
 B_1=(1+T)^0B_1=(1+T)^cB_2,
\]
the uniqueness in \eqref{eq:principal-unique} implies that $c=0$ and $B_1=B_2$. Hence every coset contains exactly one element of $\mathcal B_k(E)$, proving that $\mathcal B_k(E)$ is a transversal of $H$ in $G$. Since $|G|=|E|^{k-1}$ and $|H|=p^{\lambda(k)}$, we have
\[
 |\mathcal B_k(E)|=[G:H]=\frac{|G|}{|H|}
 =\frac{|E|^{k-1}}{p^{\lambda(k)}}.
\]

In fact, the transversal has a stronger structural property. For $k\geq2$, Lemma~\ref{lem:units} gives the internal direct-product decomposition
\[
 G=\langle1+T\rangle\times
 \prod_{\substack{1\leq j<k,\ p\nmid j\\1\leq i\leq h,\ (j,i)\ne(1,1)}}
 \langle1+\beta_iT^j\rangle.
\]
Denote the product of the remaining cyclic subgroups by $K$. By definition \eqref{eq:B}, we have $K=\mathcal B_k(E)$, and hence
\[
 G=H\times\mathcal B_k(E).
\]
Thus $\mathcal B_k(E)$ is not merely a transversal of $H$ in $G$; it is a complementary subgroup of $H$ in $G$. In particular, $H\cap\mathcal B_k(E)=\{1\}$ and $H\mathcal B_k(E)=G$. The restriction to $\mathcal B_k(E)$ of the quotient map $G\to G/H$ is therefore an isomorphism, giving
\[
 G/H\cong\mathcal B_k(E).
\]
These conclusions also hold for $k=1$, when all the groups involved are trivial.

The following consequence of Lemma~\ref{lem:units} is the common ingredient in the constructions of Sections~4 and~5.
\begin{corollary}\label{cor:principal-crl}
The permutation $\sigma:G\to G$, $u\mapsto(1+T)u$, has CRL-list
\[
 \{(B,p^{\lambda(k)}):B\in\mathcal B_k(E)\}.
\]
\end{corollary}
\begin{proof}
For $u\in G$, its orbit is
\begin{align*}
 \operatorname{Orb}_{\sigma}(u)
 &=\{\sigma^c(u):0\leq c<p^{\lambda(k)}\}\\
 &=\{(1+T)^cu:0\leq c<p^{\lambda(k)}\}=uH.
\end{align*}
Hence the cycles are precisely the cosets of $H$ in $G$, each of cardinality $p^{\lambda(k)}$. The transversal property gives exactly one representative $B$ from each cycle, proving the assertion.
\end{proof}
Knowledge of the abstract isomorphism type of the group of principal units alone does not specify these representatives in polynomial form. The constructions in the subsequent sections therefore rely on the explicit generators in Lemma~\ref{lem:units}.

For example, consider $S_4=\F_2[T]/(T^4)$. The admissible indices in Lemma~\ref{lem:units} are $j=1,3$, with $a_1(4)=2$ and $a_3(4)=1$. Hence the group of principal units has the internal direct-product decomposition
\[
 1+TS_4=\langle1+T\rangle\times\langle1+T^3\rangle
 \cong \mathbb Z/4\mathbb Z\times\mathbb Z/2\mathbb Z.
\]
Every principal unit can therefore be written uniquely as
\[
 (1+T)^a(1+T^3)^b,\qquad 0\leq a<4,\quad 0\leq b<2.
\]
Multiplication by $1+T$ increases $a$ by one modulo $4$ and leaves $b$ unchanged. Thus the two cycles correspond to $b=0$ and $b=1$, respectively. Setting $a=0$ selects exactly one representative from each cycle, giving
\[
 \mathcal B_4(\F_2)=\{1,1+T^3\}.
\]
The corresponding CRL-list is
\[
 \{(1,4),(1+T^3,4)\}.
\]
This example illustrates how the explicit direct-product decomposition in Lemma~\ref{lem:units} allows us to construct cycle representatives by setting the exponent of $1+T$ equal to zero and allowing the exponents of all remaining generators to vary independently over their prescribed ranges.

\section{Linear primary blocks}
Let $P\ne X$ be monic irreducible of degree $d$, put $Q=q^d$, and let $R_k=\F_q[X]/(P^k)$. We use the same symbol $X$ for its residue class.
The residue field $R_k/PR_k$ is isomorphic to $\F_q[X]/(P)$ and has order $Q$. The ring $R_k$ has a unique maximal ideal $PR_k$, since every element outside this ideal is a unit by the Euclidean algorithm.

Although $P$ generates the maximal ideal of $R_k$ and can be used as a parameter in a truncated polynomial representation, such a representation is not necessarily adapted to multiplication by $X$. As established in the following lemma, $R_k$ contains a coefficient field $E_k$ whose reduction modulo $P$ is isomorphic to $R_1$. Relative to the decomposition
\[
 R_k^\times=E_k^\times\times(1+PR_k),
\]
the element $X$ can be written uniquely as $X=\alpha_k u_k$, where $\alpha_k$ is the unique element of $E_k$ congruent to $X$ modulo $P$, and $u_k\in1+PR_k$. The principal unit component $u_k$ need not equal $1+P$, and the subgroups $\langle u_k\rangle$ and $\langle1+P\rangle$ need not coincide. Consequently, applying the construction of Section~3 with parameter $P$ would provide a transversal of $\langle1+P\rangle$, which need not be a transversal of the required subgroup $\langle u_k\rangle$.

To obtain a truncated polynomial representation adapted to multiplication by $X$, we define
\[
 T_k=\alpha_k^{-1}X-1.
\]
This choice gives the factorization $X=\alpha_k(1+T_k)$, in which the principal unit component of $X$ is precisely $1+T_k$. The following lemma establishes that $T_k$ generates the same maximal ideal as $P$ and that the substitution $T\mapsto T_k$ gives a ring isomorphism
\[
 E_k[T]/(T^k)\cong R_k.
\]
Consequently, the construction of Section~3 applies with parameter $T_k$, and a transversal of $\langle1+T_k\rangle$ in the group of principal units is obtained by setting the exponent of $1+T_k$ equal to zero in the unique product representation of Lemma~\ref{lem:units}, as in \eqref{eq:B}.

\begin{lemma}\label{lem:parameter}
Let $\pi_k:R_k\to R_1=\F_q[X]/(P)$ be the natural reduction map. The set
\[
 E_k=\{z\in R_k:z^Q=z\}
\]
is a coefficient field of order $Q$, and the restriction of $\pi_k$ to $E_k$ is a field isomorphism. Let $\alpha_k$ be the unique element of $E_k$ satisfying $\pi_k(\alpha_k)=X\bmod P$. Equivalently, $\alpha_k$ is the unique element of $R_k$ satisfying
\[
 \alpha_k\equiv X\pmod P,\qquad \alpha_k^Q=\alpha_k.
\]
Explicitly, $\alpha_k=X^{Q^N}$ in $R_k$ for any nonnegative integer $N$ satisfying $Q^N\geq k$. Then $T_k=\alpha_k^{-1}X-1$ generates the maximal ideal of $R_k$, and the substitution $T\mapsto T_k$ identifies $E_k[T]/(T^k)$ with $R_k$. Moreover, $X=\alpha_k(1+T_k)$.
\end{lemma}
\begin{proof}
We first show that $\pi_k|_{E_k}$ is a field isomorphism. Since the $Q$th power map is a ring endomorphism, its fixed elements form a subring $E_k$ containing $1$. Fix a nonnegative integer $N$ with $Q^N\geq k$. For any $\bar z\in R_1$, choose a lift $z\in R_k$. Since $\bar z^Q=\bar z$, we have $z^Q-z\in PR_k$. Hence
\[
 (z^Q-z)^{Q^N}=z^{Q^{N+1}}-z^{Q^N}=0.
\]
Thus $z^{Q^N}\in E_k$ and $\pi_k(z^{Q^N})=\bar z$, proving surjectivity. If $u\in E_k$ has zero residue, then $u\in PR_k$ and $u=u^{Q^N}=0$, proving injectivity. Consequently, $E_k$ is a field of order $Q$.

The unique element $\alpha_k\in E_k$ with residue $X\bmod P$ is therefore $X^{Q^N}$, by the preceding construction. Since $P\ne X$, we have $\alpha_k\ne0$. Also, $\F_q\subseteq E_k$, so $P(\alpha_k)\in E_k$. Its residue is zero, and injectivity gives $P(\alpha_k)=0$.

Next, put $T_k=\alpha_k^{-1}X-1$. Since $\pi_k(\alpha_k)=\pi_k(X)\ne0$, we have
\[
 \pi_k(T_k)=\pi_k(\alpha_k)^{-1}\pi_k(X)-1=0.
\]
Thus $T_k\in PR_k$. Substituting $X=\alpha_k+\alpha_kT_k$ into $P(X)$ and using $P(\alpha_k)=0$, we obtain
\[
 P(X)=T_kv,\qquad v=\alpha_kP'(\alpha_k)+T_kg(T_k)
\]
for some $g\in E_k[T]$, by collecting the terms of degree at least two in $T_k$ in the expansion of $P(\alpha_k+\alpha_kT_k)$. Since $P$ is separable and $\alpha_k$ is a nonzero root of $P$, we have $\alpha_kP'(\alpha_k)\ne0$ in $E_k$. As $\pi_k|_{E_k}$ is injective and $\pi_k(T_k)=0$, it follows that
\[
 \pi_k(v)=\pi_k(\alpha_kP'(\alpha_k))\ne0.
\]
Hence $v$ lies outside the unique maximal ideal $PR_k$ and is a unit. Consequently, $T_k=Pv^{-1}$, so $T_kR_k=PR_k$. Moreover, $T_k^j=P^jv^{-j}$ for every nonnegative integer $j$. In particular, $T_k^k=0$ and $T_k^{k-1}\ne0$.

Since $T_k^k=0$, evaluation at $T_k$ annihilates the ideal $(T^k)$ of $E_k[T]$ and therefore induces a well-defined ring homomorphism
\[
 \varphi:E_k[T]/(T^k)\longrightarrow R_k,\qquad f(T)\longmapsto f(T_k).
\]
To verify surjectivity, take any $f\in R_k$ and set $g_0=f$. For each $i=0,\ldots,k-1$, choose $a_i\in E_k$ with $\pi_k(a_i)=\pi_k(g_i)$. Then $g_i-a_i\in PR_k=T_kR_k$, so there exists $g_{i+1}\in R_k$ such that $g_i=a_i+T_kg_{i+1}$. Successive substitution yields
\[
 f=\sum_{i=0}^{k-1}a_iT_k^i+T_k^kg_k
  =\sum_{i=0}^{k-1}a_iT_k^i.
\]
Thus $f$ belongs to the image of $\varphi$. The domain has cardinality $|E_k|^k=Q^k$, while the codomain has cardinality $q^{dk}=Q^k$, since $P^k$ has degree $dk$. Hence $\varphi$ is bijective, establishing the asserted ring isomorphism.

Finally, the definition of $T_k$ gives $1+T_k=\alpha_k^{-1}X$. Multiplying by the unit $\alpha_k$ yields the desired identity $X=\alpha_k(1+T_k)$.
\end{proof}

The reason for the particular choice $T_k=\alpha_k^{-1}X-1$ is that the factorization $X=\alpha_k(1+T_k)$ separates the part of the action whose order is coprime to $p$ from the part whose order is a power of $p$. Moreover, the second factor is precisely the generator whose exponent is set to zero in \eqref{eq:B}. No discrete logarithm in the group of principal units is needed.

To extend the coset construction from units to all of $R_e$, we partition the nonzero states according to the exact power of $P$ dividing them. A state divisible by $P^{e-k}$ but not by $P^{e-k+1}$ is uniquely represented as $P^{e-k}u$ with $u$ a unit modulo $P^k$. Multiplication by $X$ preserves this divisibility because $X$ is a unit. Thus each such set of states is invariant, and its cycle problem reduces to the unit group of the smaller ring $R_k$. The zero state is treated separately.

\begin{theorem}\label{thm:linear}
Let $q=p^s$, where $p$ is prime and $s\geq1$, and let $P\in\F_q[X]$ be monic irreducible of degree $d$ with $P\ne X$. Let $e\geq1$, put $Q=q^d$, and define $R_k=\F_q[X]/(P^k)$ for $1\leq k\leq e$. Write $X$ for its residue class in each ring. Let $o=\ord_P(X)$ be the multiplicative order of $X$ in $R_1^\times$.

For each $k$, define
\[
 E_k=\{z\in R_k:z^Q=z\},\qquad
 \alpha_k=X^{Q^N},\qquad T_k=\alpha_k^{-1}X-1,
\]
where $N$ is any nonnegative integer with $Q^N\geq k$. By Lemma~\ref{lem:parameter}, $E_k$ is a field of order $Q=p^{sd}$. Choose a primitive element $\zeta_k$ of $E_k$ and an $\F_p$-basis $1=\beta_1,\beta_2,\ldots,\beta_{sd}$ of $E_k$ (the choices may depend on $k$). Put
\[
 \lambda(k)=\min\{a\in\mathbb Z_{\geq0}:p^a\geq k\},\qquad
 a_j(k)=\min\{a\in\mathbb Z_{\geq0}:jp^a\geq k\}
\]
for $1\leq j<k$ with $p\nmid j$. Let $T$ be an indeterminate over $E_k$. By Lemma~\ref{lem:parameter}, the substitution $T\mapsto T_k$ induces a ring isomorphism $E_k[T]/(T^k)\to R_k$. Define the following subset of $E_k[T]/(T^k)$ by
\[
 \mathcal B_k(E_k)=
 \left\{\prod_{\substack{1\leq j<k,\ p\nmid j\\1\leq i\leq sd,\ (j,i)\ne(1,1)}}
 (1+\beta_iT^j)^{c_{j,i}}:\ 0\leq c_{j,i}<p^{a_j(k)},\ c_{j,i}\in\mathbb Z\right\},
\]
with the empty product interpreted as $1$ when $k=1$. For each $B(T)\in\mathcal B_k(E_k)$, let $B(T_k)$ denote its image in $R_k$ under the above isomorphism. Set
\begin{equation}\label{eq:transversal}
 \mathcal T_k=\{\zeta_k^r B(T_k):0\leq r<(Q-1)/o,\ r\in\mathbb Z,\ B\in\mathcal B_k(E_k)\}.
\end{equation}
Then a cycle representative--length list (CRL-list) for the permutation $f\mapsto Xf$ of $R_e$ is
\begin{equation}\label{eq:linear}
 \{(0,1)\}\ \cup\ \bigcup_{k=1}^e\{(P^{e-k}u,\ o p^{\lambda(k)}):u\in\mathcal T_k\}.
\end{equation}
Here each pair consists of a representative and its cycle length, and exactly one pair is supplied for each cycle. In forming $P^{e-k}u$ in $R_e$, one may use any polynomial representative of $u\in R_k$; the result is independent of this choice. The number of cycles contributed by the $k$th family is $Q^{k-1}(Q-1)/(o p^{\lambda(k)})$.
\end{theorem}
\begin{proof}
We first determine the order of $X$ in $R_k^\times$ and construct a transversal of the subgroup it generates, for each $1\leq k\leq e$.
By Lemma~\ref{lem:parameter}, the reduction map $\pi_k$ restricts to a field isomorphism from $E_k$ onto $R_1$, sends $\alpha_k$ to $X\bmod P$, and gives the factorization
\[
 X=\alpha_k(1+T_k),\qquad R_k\cong E_k[T]/(T^k),
\]
where the isomorphism sends $T$ to $T_k$. In particular, $\alpha_k$ has order $o$ because its image under the field isomorphism has order $o$. Since $o$ divides $Q-1$, it is coprime to $p$.

For $k\geq2$, Lemma~\ref{lem:units}, applied with $E=E_k$ and $T$ identified with $T_k$, gives the order $p^{a_1(k)}=p^{\lambda(k)}$ of $1+T_k$. For $k=1$, we have $T_1=0$ and $\lambda(1)=0$, so the same formula holds.

By Lemma~\ref{lem:parameter}, every unit of $R_k$ has a unique expansion $a_0+a_1T_k+\cdots+a_{k-1}T_k^{k-1}$ with $a_i\in E_k$ and $a_0\ne0$. Indeed, the residue of this expansion modulo $P$ is the residue of $a_0$, and a nonzero residue characterizes units. Factoring out $a_0$ gives a unique product of an element of $E_k^\times$ and an element of $1+T_kR_k$. Since the ring is commutative, this gives the internal direct product
\[
 R_k^\times=E_k^\times\times(1+T_kR_k).
\]
In this decomposition the two components of $X$ are $\alpha_k$ and $1+T_k$. Put $H_k=\langle\alpha_k\rangle$ and $J_k=\langle1+T_k\rangle$. Every power of $X$ belongs to $H_kJ_k$. Conversely, given $\alpha_k^a\in H_k$ and $(1+T_k)^b\in J_k$, the Chinese remainder theorem gives an integer $n$ satisfying
\[
 n\equiv a\pmod o,\qquad n\equiv b\pmod{p^{\lambda(k)}},
\]
because the two moduli are coprime. Consequently, $X^n=\alpha_k^a(1+T_k)^b$. The intersection of $H_k$ and $J_k$ is trivial, since their orders are coprime. We therefore obtain
\[
 \langle X\rangle=H_k\times J_k,
 \qquad |\langle X\rangle|=op^{\lambda(k)}.
\]

We next verify the transversal in \eqref{eq:transversal}. Put $m_k=(Q-1)/o$. Since $E_k^\times=\langle\zeta_k\rangle$ is cyclic of order $Q-1$, its unique subgroup of order $o$ is $\langle\zeta_k^{m_k}\rangle=H_k$. For any integer $t$, division by $m_k$ gives $t=m_k b+r$ with $0\leq r<m_k$. Hence $\zeta_k^tH_k=\zeta_k^rH_k$. Moreover, two such representatives $\zeta_k^r$ and $\zeta_k^{r'}$ belong to the same coset only if $m_k$ divides $r-r'$, which in the prescribed range implies $r=r'$. Thus the indicated powers of $\zeta_k$ form a transversal of $H_k$.

By Lemma~\ref{lem:units} and the unique representation \eqref{eq:principal-unique}, transported through the isomorphism of Lemma~\ref{lem:parameter}, every principal unit has a unique expression
\[
 (1+T_k)^c B(T_k),\qquad
 0\leq c<p^{\lambda(k)},\quad B\in\mathcal B_k(E_k).
\]
Equivalently, Corollary~\ref{cor:principal-crl} identifies the elements $B(T_k)$ as representatives of the cosets of $J_k$ in $1+T_kR_k$. Combining the two component transversals, every unit of $R_k$ can be written as
\[
 h\,(1+T_k)^c\,\zeta_k^r B(T_k),
 \qquad h\in H_k,
\]
with $r,c,B$ in the ranges above. Its coset modulo $\langle X\rangle=H_k\times J_k$ is therefore represented by $\zeta_k^r B(T_k)$. If two such representatives lie in the same coset, comparison of their $E_k^\times$ components gives equality of the exponents $r$, and comparison of their principal unit components gives equality of the polynomials $B$ modulo $T^k$. Hence $\mathcal T_k$ contains exactly one representative of each coset of $\langle X\rangle$ in $R_k^\times$.

To pass from units to the whole state space, define
\[
 D_k=P^{e-k}R_e\setminus P^{e-k+1}R_e,
 \qquad 1\leq k\leq e.
\]
Every nonzero element of $R_e$ lies in exactly one $D_k$: a polynomial representative has a largest power $P^j$ dividing it with $0\leq j<e$, and adding a multiple of $P^e$ does not change this largest exponent. Taking $k=e-j$ gives the required membership. Thus the sets $D_k$, together with $\{0\}$, partition $R_e$.

Consider the map
\[
 \theta_k:R_k\longrightarrow P^{e-k}R_e,
 \qquad u\longmapsto P^{e-k}u.
\]
Here multiplication is performed on a polynomial representative of $u$ and the result is reduced modulo $P^e$. If two representatives differ by a multiple of $P^k$, their products by $P^{e-k}$ differ by a multiple of $P^e$, so the map is well defined. If $\theta_k(u)=\theta_k(v)$, then $P^e$ divides $P^{e-k}(u-v)$ for polynomial representatives of $u,v$. Cancellation in $\F_q[X]$ gives $P^k\mid(u-v)$, so $u=v$ in $R_k$. Surjectivity follows from the definition of the ideal $P^{e-k}R_e$. Moreover, $\theta_k(u)$ belongs to $D_k$ exactly when $u$ is not divisible by $P$, that is, exactly when $u\in R_k^\times$. Hence $\theta_k$ restricts to a bijection from $R_k^\times$ onto $D_k$.

Since $P\ne X$, multiplication by $X$ is invertible in both $R_k$ and $R_e$. It preserves $D_k$, and the identity
\[
 \theta_k(Xu)=P^{e-k}Xu=X\theta_k(u)
\]
shows that the restricted bijection intertwines multiplication by $X$ on $R_k^\times$ and on $D_k$. In particular, for every nonnegative integer $n$, $\theta_k(X^nu)=X^n\theta_k(u)$. The two actions therefore have corresponding cycles of the same length.

For $u\in R_k^\times$, its orbit under multiplication by $X$ is the coset $u\langle X\rangle$. Indeed, its successive iterates are $X^nu$, and $X^nu=u$ if and only if $X^n=1$, by multiplication by $u^{-1}$. Thus the cycle length is $op^{\lambda(k)}$. Since $\mathcal T_k$ is a transversal of $\langle X\rangle$, its elements represent all cycles on $R_k^\times$ exactly once. Applying $\theta_k$ gives the CRL-list
\[
 \{(P^{e-k}u,op^{\lambda(k)}):u\in\mathcal T_k\}
\]
for the action on $D_k$.

Finally, the truncated polynomial representation of Lemma~\ref{lem:parameter} gives $|R_k^\times|=(Q-1)Q^{k-1}$, since the constant coefficient is nonzero and the other $k-1$ coefficients are arbitrary. All cycles on $D_k$ have length $op^{\lambda(k)}$, so their number is
\[
 |\mathcal T_k|=\frac{|R_k^\times|}{|\langle X\rangle|}
 =\frac{(Q-1)Q^{k-1}}{op^{\lambda(k)}}.
\]
The zero element is fixed by multiplication by $X$ and contributes the pair $(0,1)$. Taking the union over the disjoint invariant sets $D_k$ and adding this pair yields \eqref{eq:linear}, as required.
\end{proof}

The cycle counts in Theorem~\ref{thm:linear} recover the linear cases of \cite[Proposition 2.1]{BW}. Indeed, summing the subset sizes $Q^{k-1}(Q-1)$ over those $k$ with $\lambda(k)=a$ and dividing by $op^a$ gives the number of cycles of that length, with the zero representative counted separately. The transversal \eqref{eq:transversal} supplies the additional representative data.

\begin{remark}
The order $o$ and a primitive element of the residue field suffice for the construction; no discrete logarithm of $\alpha_k$ is required. One may choose the coefficient field, primitive element and basis at exponent $e$ and reduce them consistently to every smaller exponent. The explicit lifting formula in Lemma~\ref{lem:parameter} also avoids a search for the coefficient field.
\end{remark}

\section{Fixed-point-free affine blocks}
Put $Y=X-1$ and consider $U_e(f)=(1+Y)f+1$ on $\F_q[Y]/(Y^e)$. The affine term prevents $U_e$ from being multiplication by a ring element. It has no fixed point, since the equation $Yf=-1$ is impossible after reduction modulo $Y$. To absorb the added constant into multiplication, we encode $f$ as $1+Yf$. The extra power of $Y$ in this encoding requires a ring truncated at $Y^{e+1}$, rather than $Y^e$; otherwise the highest coefficient of $f$ would be lost.

The encoding is based on the identity $1+YU_e(f)=(1+Y)(1+Yf)$. It converts the added constant into part of a multiplicative action, without requiring a fixed point. Consequently the same transversal used for the principal unit part of a linear block also handles the entire affine block. The difference between the two cases lies in the state space on which the transversal construction is applied. In the linear case, the nonzero elements of $R_e$ are partitioned according to their divisibility by $P$, and the action on each subset $D_k$ is identified with multiplication by $X$ on the unit group of $\F_q[X]/(P^k)$, as established in Theorem~\ref{thm:linear}. In the affine case, the entire state space is identified with the group of principal units of $\F_q[Y]/(Y^{e+1})$.

\begin{theorem}\label{thm:affine}
Let $q=p^s$ with $p$ prime, let $e\geq1$, and consider the permutation $U_e(f)=(1+Y)f+1$ of $\F_q[Y]/(Y^e)$. Fix an $\F_p$-basis $1=\beta_1,\ldots,\beta_s$ of $\F_q$. Put $k=e+1$, $\lambda(k)=\min\{a\geq0:p^a\geq k\}$, and $a_j(k)=\min\{a\geq0:jp^a\geq k\}$ for $1\leq j<k$ with $p\nmid j$. Define, modulo $Y^k$,
\[
 \mathcal B_k(\F_q)=\left\{\prod_{\substack{1\leq j<k,\ p\nmid j\\1\leq i\leq s,\ (j,i)\ne(1,1)}}
 (1+\beta_iY^j)^{c_{j,i}}:0\leq c_{j,i}<p^{a_j(k)}\right\}.
\]
A CRL-list of $U_e$ is
\begin{equation}\label{eq:affine-list}
 \left\{\left(\frac{B(Y)-1}{Y},p^{\lambda(e+1)}\right):B\in\mathcal B_{e+1}(\F_q)\right\}.
\end{equation}
The quotient in the first coordinate is taken modulo $Y^e$. In particular, all cycles have length $p^{\lambda(e+1)}$, and their number is $q^e/p^{\lambda(e+1)}$.
\end{theorem}
\begin{proof}
Write $S=\F_q[Y]/(Y^{e+1})$ and $G=1+YS$. Consider the map $\Psi:\F_q[Y]/(Y^e)\to G$ given by $\Psi(f)=1+Yf$. If two polynomial representatives of $f$ differ by a multiple of $Y^e$, their images differ by a multiple of $Y^{e+1}$, so the map is well defined. Conversely, if $\Psi(f)=\Psi(g)$, then $Y(f-g)$ is divisible by $Y^{e+1}$, so $f-g$ is divisible by $Y^e$. This proves injectivity. Every element of $G$ has the form $1+Yh$ for some $h\in S$; reducing $h$ modulo $Y^e$ gives a preimage. Thus $\Psi$ is bijective, with inverse $B\mapsto(B-1)/Y$ modulo $Y^e$.

The identity
\[
 \Psi(U_e(f))=1+Y((1+Y)f+1)=(1+Y)\Psi(f)
\]
holds modulo $Y^{e+1}$. Iterating this identity gives
\[
 \Psi(U_e^r(f))=(1+Y)^r\Psi(f)\qquad(r\geq0).
\]
Indeed, the case $r=0$ follows from $U_e^0=\operatorname{id}$. If the identity holds for $r$, then
\begin{align*}
 \Psi(U_e^{r+1}(f))&=(1+Y)\Psi(U_e^r(f))\\
 &=(1+Y)^{r+1}\Psi(f),
\end{align*}
which proves the identity by induction. Since $\Psi(f)$ is a unit and $\Psi$ is injective, $U_e^r(f)=f$ if and only if $(1+Y)^r=1$ in $S$. Applying Lemma~\ref{lem:units} with $E=\F_q$, $T=Y$ and $k=e+1$, the order of the generator indexed by $(1,1)$ is $p^{a_1(k)}=p^{\lambda(k)}$. Hence every state has cycle length $p^{\lambda(k)}$.

The orbit of $u\in G$ under multiplication by $1+Y$ is precisely the coset $u\langle1+Y\rangle$. By Lemma~\ref{lem:units} and the unique decomposition \eqref{eq:principal-unique}, every such coset contains exactly one element of the family \eqref{eq:B}, evaluated at $T=Y$. Equivalently, Corollary~\ref{cor:principal-crl} gives the CRL-list of this multiplication action. Transporting these representatives through $\Psi^{-1}$ gives exactly \eqref{eq:affine-list}; bijectivity and the intertwining identity ensure that no cycle is omitted or represented twice. Finally, the state space has $q^e$ elements and each cycle has $p^{\lambda(e+1)}$ elements, giving the asserted number of cycles.
\end{proof}

The common length $p^{\lambda(e+1)}$ is the unified form of the two fixed-point-free cases in \cite[Proposition 2.1]{BW}: it equals $pe$ when $e$ is a power of $p$, and $p^{\lambda(e)}$ otherwise. The additional information in \eqref{eq:affine-list} is an explicit representative for each such cycle.

\begin{example}\label{ex:affine}
For $q=2$ and $e=5$, consider $U_5(f)=(1+Y)f+1$ on $\F_2[Y]/(Y^5)$. Put $S=\F_2[Y]/(Y^6)$. Applying Lemma~\ref{lem:units} with $E=\F_2$, $T=Y$ and $k=6$ gives the internal direct product
\[
 1+YS=\langle1+Y\rangle\times\langle1+Y^3\rangle\times\langle1+Y^5\rangle.
\]
The three generators have orders $8,2,2$, respectively, since $(1+Y)^4=1+Y^4\ne1$, $(1+Y)^8=1$, and $(1+Y^3)^2=(1+Y^5)^2=1$ in $S$. By Corollary~\ref{cor:principal-crl}, a transversal of $\langle1+Y\rangle$ is obtained by omitting the first cyclic factor:
\begin{align*}
 \mathcal B_6(\F_2)
 &=\{(1+Y^3)^a(1+Y^5)^b:a,b\in\{0,1\}\}\\
 &=\{1,1+Y^3,1+Y^5,1+Y^3+Y^5\},
\end{align*}
where the last equality follows from $Y^8=0$ in $S$. By Theorem~\ref{thm:affine}, applying the inverse bijection $B\mapsto(B-1)/Y$ modulo $Y^5$ to these four elements gives the CRL-list
\[
 \{(0,8),(Y^2,8),(Y^4,8),(Y^2+Y^4,8)\}.
\]
Thus $U_5$ has exactly four cycles, each of length $8$, accounting for all $32$ elements of $\F_2[Y]/(Y^5)$.
\end{example}

\section{The general CRL-list}
We now combine the local CRL-lists. A single tuple of representatives for each choice of local cycles does not, in general, represent all cycles of the product. For example, two cycles of length $2$ give four pairs of states, and simultaneous iteration returns after two steps, producing two cycles rather than one. The missing information is the relative position of the coordinates within their respective cycles. The following lemma introduces phase parameters to distinguish these cycles while avoiding enumeration of their states.

To relate this problem to the earlier cycle-type framework, let $\operatorname{CT}(F)=\prod_{r\geq1}x_r^{e_r}$, where $e_r$ is the number of cycles of length $r$ of $F$. For two cycle-type monomials the Wei--Xu product \cite[Definition 2.2]{WeiXu}, used in \cite[Eq.~(1)]{BMW}, is
\begin{equation}\label{eq:weixu}
 \left(\prod_r x_r^{e_r}\right)\WX\left(\prod_s x_s^{f_s}\right)
 =\prod_{r,s}x_{\lcm(r,s)}^{e_rf_s\gcd(r,s)}.
\end{equation}
Indeed, the product of a cycle of length $r$ and one of length $s$ contains $rs$ states, each of period $\lcm(r,s)$, and hence contains $\gcd(r,s)$ cycles. Consequently $\operatorname{CT}(F\times G)=\operatorname{CT}(F)\WX\operatorname{CT}(G)$. The formula counts the resulting cycles but does not distinguish their representatives. The phase parameters below supply precisely this missing information.

We first recall the elementary direct-product construction in a form convenient for our purposes; see also the discussion of CRL-lists in \cite[Section 2.3]{BPW}.
\begin{lemma}\label{lem:product}
Let $t\geq1$, and for each $1\leq i\leq t$ let $F_i$ be a permutation of a finite set $S_i$. Choose an element $a_i\in S_i$ of cycle length $\ell_i$, and denote its cycle by
\[
 C_i=\{F_i^j(a_i):0\leq j<\ell_i\},
\]
where $F_i^j$ denotes the $j$-fold iterate of $F_i$, with $F_i^0$ the identity map. Define the product permutation $F$ on $S_1\times\cdots\times S_t$ by
\[
 F(x_1,\ldots,x_t)=(F_1(x_1),\ldots,F_t(x_t)).
\]
For $1\leq i\leq t$, put $L_i=\lcm(\ell_1,\ldots,\ell_i)$. Then $C_1\times\cdots\times C_t$ is invariant under $F$, and a complete set of representatives of its cycles is
\begin{equation}\label{eq:product}
 (a_1,F_2^{j_2}(a_2),\ldots,F_t^{j_t}(a_t)),\qquad
 0\leq j_i<\gcd(L_{i-1},\ell_i)\quad(2\leq i\leq t).
\end{equation}
Each tuple in \eqref{eq:product} represents exactly one cycle, distinct tuples represent distinct cycles, and all these cycles have length $L_t$. In particular, their number is
\[
 \prod_{i=2}^t\gcd(L_{i-1},\ell_i)
 =\frac{\ell_1\cdots\ell_t}{L_t}.
\]
For $t=1$, the tuple is simply $(a_1)$ and the empty product is interpreted as $1$.
\end{lemma}
\begin{proof}
For two cycles of lengths $r,s$, identify their product with $\mathbb Z/r\mathbb Z\times\mathbb Z/s\mathbb Z$, on which the action adds $(1,1)$. Each orbit has length $\lcm(r,s)$, and the difference of the two coordinates modulo $\gcd(r,s)$ is invariant. Conversely, $(u,v)$ and $(u',v')$ are on the same orbit exactly when there is an integer $n$ satisfying $n\equiv u'-u\pmod r$ and $n\equiv v'-v\pmod s$. The generalized Chinese remainder theorem says this is possible exactly when the right-hand sides agree modulo $\gcd(r,s)$. Hence the difference is a complete invariant. Representatives are $(0,j)$ for $0\leq j<\gcd(r,s)$. Induction, combining the first $i-1$ factors with the $i$th, proves the assertion.
\end{proof}

For instance, if two cycles have lengths $2$ and $4$, their product contains eight points but is not a single cycle. The two representatives are $(a,b)$ and $(a,G(b))$, where $G$ is the second permutation; both cycles have length $4$. More generally, the number of cycles in a product of two selected cycles is $rs/\lcm(r,s)=\gcd(r,s)$. The phase parameter $j$ in \eqref{eq:product} distinguishes these cycles; merely taking the product of the local representatives would miss cycles whenever the lengths are not coprime.

For a CRL-list $\mathcal L$, define the forgetful map
\[
 \Theta(\mathcal L)=\prod_{(a,r)\in\mathcal L}x_r.
\]
Thus $\Theta(\CRL(F))=\operatorname{CT}(F)$. For fixed permutations $F,G$ and chosen CRL-lists $\mathcal L,\mathcal M$, define their representative-level product by
\[
 \mathcal L\star_{F,G}\mathcal M=
 \bigcup_{(a,r)\in\mathcal L,\,(b,s)\in\mathcal M}
 \{((a,G^j(b)),\lcm(r,s)):0\leq j<\gcd(r,s)\}.
\]
Lemma~\ref{lem:product} shows that this is a CRL-list of $F\times G$. Moreover,
\begin{equation}\label{eq:forgetful}
 \Theta(\mathcal L\star_{F,G}\mathcal M)
 =\Theta(\mathcal L)\WX\Theta(\mathcal M).
\end{equation}
To see this directly, each pair $(a,r),(b,s)$ contributes exactly $\gcd(r,s)$ factors $x_{\lcm(r,s)}$ to the left-hand side. Grouping the pairs by their lengths yields \eqref{eq:weixu}. Thus the Wei--Xu product is recovered by forgetting the representatives. The representative-level construction depends on the component permutations and the chosen representatives, not just their cycle types; we do not require a canonical product on arbitrary CRL-lists independent of these choices.

For example, if $F=(a_0,a_1,a_2,a_3)$ and $G=(b_0,b_1,b_2,b_3,b_4,b_5)$, then $x_4\WX x_6=x_{12}^2$. The representative-level product gives $\{((a_0,b_0),12),((a_0,b_1),12)\}$. The two phases distinguish the two cycles, information that the monomial $x_{12}^2$ does not retain.

\begin{theorem}\label{thm:main}
Let $q$ be a prime power, $V=\F_q^m$ with $m\geq1$, and $A(x)=Mx+v$, where $M\in\operatorname{GL}_m(\F_q)$ and $v\in V$. Give $V$ the $\F_q[X]$-module structure $g(X)\cdot x=g(M)x$. Choose an elementary divisor isomorphism $\Phi:V\to\bigoplus_{i=1}^t R_i$, where $R_i=\F_q[X]/(P_i^{e_i})$, the $P_i$ are monic irreducibles different from $X$, and $e_i\geq1$. Write $\Phi(v)=(b_1,\ldots,b_t)$ and set $A_i(f)=Xf+b_i$ on $R_i$. For each $i$, form a local list $\mathcal R_i$ as follows.
\begin{enumerate}
\item If $P_i\ne X-1$, or if $P_i=X-1$ and $b_i\in (X-1)R_i$, choose $w_i$ with $(X-1)w_i=-b_i$. Take the explicit linear list of Theorem~\ref{thm:linear}, given by \eqref{eq:linear}, for $P_i,e_i$ and add $w_i$ to each representative, leaving the lengths unchanged.
\item Otherwise $P_i=X-1$ and $b_i$ is a unit. Identify $R_i$ with $\F_q[Y]/(Y^{e_i})$ by $Y=X-1$. Take the list of Theorem~\ref{thm:affine}, given by \eqref{eq:affine-list}, for $e_i$ and multiply each representative by $b_i$, leaving the lengths unchanged.
\end{enumerate}
For each choice $(a_i,\ell_i)\in\mathcal R_i$, let $L_i=\lcm(\ell_1,\ldots,\ell_i)$. Then a CRL-list of $A$ consists of all pairs
\begin{equation}\label{eq:main}
 \left(\Phi^{-1}(a_1,A_2^{j_2}(a_2),\ldots,A_t^{j_t}(a_t)),\ L_t\right),
 \qquad 0\leq j_i<\gcd(L_{i-1},\ell_i)\quad(2\leq i\leq t).
\end{equation}
The iterates can be evaluated without tracing cycles, using
\begin{equation}\label{eq:iterate}
 A_i^j(f)=X^jf+b_i\sum_{r=0}^{j-1}X^r\pmod{P_i^{e_i}}.
\end{equation}
\end{theorem}
\begin{proof}
By \eqref{eq:decomp} and \eqref{eq:block}, whenever $\Phi(x)=(f_1,\ldots,f_t)$, we have
\[
 \Phi(A(x))=(A_1(f_1),\ldots,A_t(f_t)).
\] Thus $\Phi$ conjugates $A$ to the componentwise permutation $D=A_1\times\cdots\times A_t$.

In the first case of the statement, Lemma~\ref{lem:normal} guarantees the existence of $w_i$ and gives the bijection $C_i(f)=f+w_i$ satisfying $A_i(C_i(f))=C_i(Xf)$. Theorem~\ref{thm:linear} supplies exactly one representative of each multiplication cycle and its length. Since $A_i^r(C_i(f))=C_i(X^rf)$ for every $r\geq0$, bijectivity of $C_i$ preserves both cycle membership and cycle lengths. Hence adding $w_i$ gives exactly the required local list. In the remaining case, Lemma~\ref{lem:normal} shows that $b_i$ is a unit and that $C_i(f)=b_if$ conjugates $U_{e_i}$ to $A_i$. Under $Y=X-1$, the canonical map is $(1+Y)f+1$. Theorem~\ref{thm:affine} gives its CRL-list, and the same conjugacy argument shows that multiplication of each representative by $b_i$ gives a CRL-list of $A_i$ without changing any length.

Each state of the product belongs to exactly one product of selected local cycles, since the local cycles partition their respective state spaces. Each such product is invariant under $D$. For a choice $(a_i,\ell_i)\in\mathcal R_i$, Lemma~\ref{lem:product} gives precisely the tuples in \eqref{eq:product}, with the indicated ranges of $j_i$. Their common period is $L_t$: a positive iterate fixes the tuple exactly when its exponent is divisible by every $\ell_i$. The number of representatives in this product is
\[
 \prod_{i=2}^t\gcd(L_{i-1},\ell_i)
 =\prod_{i=2}^t\frac{L_{i-1}\ell_i}{L_i}
 =\frac{\prod_{i=1}^t\ell_i}{L_t},
\]
where the empty product is $1$ if $t=1$. Lemma~\ref{lem:product} ensures that these representatives belong to distinct cycles and exhaust the cycles in the selected product. Taking all choices of local pairs therefore gives a CRL-list of $D$. Since $A^r(\Phi^{-1}(z))=\Phi^{-1}(D^r(z))$ for every $r\geq0$, applying $\Phi^{-1}$ preserves lengths and gives exactly \eqref{eq:main}.

For completeness, \eqref{eq:iterate} holds for $j=0$ with an empty sum. If it holds for $j$, then in $R_i$,
\begin{align*}
 A_i^{j+1}(f)&=X A_i^j(f)+b_i\\
 &=X^{j+1}f+b_i\sum_{r=1}^{j}X^r+b_i\\
 &=X^{j+1}f+b_i\sum_{r=0}^{j}X^r.
\end{align*}
This proves the iterate formula by induction and completes the construction.
\end{proof}

Theorem~\ref{thm:main} answers Problem 6.1 of \cite{BMW}. All choices in the formula have explicit ranges. The sum of the represented lengths equals $q^m$, since each product of selected local cycles contributes $\prod_i\ell_i/L_t$ representatives of length $L_t$.

For practical use, the construction can be organized into the following steps.
\begin{enumerate}
\item Compute a basis of $V$ adapted to the elementary divisor decomposition of $M$ and express $v$ in that basis. This supplies $P_i,e_i,b_i$ and the coordinate maps $\Phi,\Phi^{-1}$.
\item For each block, solve the fixed-point equation if possible; otherwise use the scaling of Lemma~\ref{lem:normal}.
\item Construct the appropriate local list using \eqref{eq:linear} or \eqref{eq:affine-list}. In the linear case the residue-field order, a primitive element, and an $\F_p$-basis determine all parameters.
\item Transfer the local representatives back by translation or scaling, choose the phase parameters in \eqref{eq:main}, and apply $\Phi^{-1}$.
\end{enumerate}
No step requires following every state along its orbit. The list may nevertheless be large, since even the identity permutation has one representative per state.

As a small example in ordinary vector coordinates, let $M=\operatorname{diag}(2,1)$ over $\F_3$ and $v=(1,1)^T$. The corresponding affine permutation is $A(x,y)=(2x+1,y+1)$. The first coordinate permutation $A_1(x)=2x+1$ has the fixed point $2$ and the cycle $(0,1)$, whereas the second coordinate permutation $A_2(y)=y+1$ has a single cycle of length $3$ represented by $0$. Thus their respective CRL-lists are
\[
 \mathcal R(A_1)=\{(2,1),(0,2)\},\qquad \mathcal R(A_2)=\{(0,3)\}.
\]
Since $\gcd(1,3)=\gcd(2,3)=1$, Lemma~\ref{lem:product} shows that each Cartesian product of the corresponding component cycles yields exactly one cycle of $A$, with the phase parameter $j_2=0$. The resulting cycle lengths are $\operatorname{lcm}(1,3)=3$ and $\operatorname{lcm}(2,3)=6$. Consequently, applying Theorem~\ref{thm:main} gives the CRL-list
\[
 \mathcal R(A)=\{((2,0),3),((0,0),6)\}.
\]
These two cycles account for all $3+6=9$ elements of $\F_3^2$.

\begin{example}\label{ex:linear}
We illustrate Theorem~\ref{thm:main} by constructing a CRL-list of an affine permutation on an $11$-dimensional vector space over $\F_2$. The linear part has two elementary divisors, $(X^2+X+1)^3$ and $(X-1)^5$. We first construct the CRL-lists of the corresponding component permutations and then combine them using Lemma~\ref{lem:product} to obtain a complete CRL-list of the original affine permutation.

Let $q=2$, $P=X^2+X+1$ and $e=3$. Consider the linear permutation $L(f)=Xf$ on $R_3=\F_2[X]/(P^3)$, where multiplication is taken modulo $P^3$. Since $P^3$ has degree six, each element has a unique polynomial representative of degree less than six, and $R_3$ contains $2^6=64$ elements. The element $X$ is a unit because $\gcd(X,P)=1$. For instance, $L^2(f)=X^2f$ and, more generally, $L^n(f)=X^nf$, with all products reduced modulo $P^3$.

\medskip\noindent\textbf{Step 1. Partition of the state space and determination of cycle lengths.}
Following the proof of Theorem~\ref{thm:linear}, we partition the nonzero elements of $R_3$ into the sets
\[
 D_k=P^{3-k}R_3\setminus P^{4-k}R_3,\qquad k=1,2,3.
\]
Explicitly, $D_1=P^2R_3\setminus\{0\}$, $D_2=PR_3\setminus P^2R_3$, and $D_3=R_3\setminus PR_3$. These sets are invariant under $L$ because multiplication by the unit $X$ preserves divisibility by powers of $P$.

As in the proof of Theorem~\ref{thm:linear}, with $R_k=\F_2[X]/(P^k)$, the map
\[
 \theta_k:R_k^\times\longrightarrow D_k,\qquad u\longmapsto P^{3-k}u,
\]
is a bijection satisfying $\theta_k(Xu)=X\theta_k(u)$. Thus the cycles on $D_k$ correspond to the cycles of multiplication by $X$ on $R_k^\times$, with the same lengths.

Put $\mathcal E=\{0,1,X,X+1\}$, the set of polynomial representatives modulo $P$, and $\mathcal E^*=\{1,X,X+1\}$. The three invariant sets are explicitly given by
\begin{align*}
 D_1&=\{P^2,XP^2,(X+1)P^2\},\\
 D_2&=\{aP+bP^2:a\in\mathcal E^*,\ b\in\mathcal E\},\\
 D_3&=\{a+bP+cP^2:a\in\mathcal E^*,\ b,c\in\mathcal E\}.
\end{align*}
Consequently,
\[
 |D_1|=3,\qquad |D_2|=12,\qquad |D_3|=48.
\]
Together with zero, these sets account for all $64$ elements of $R_3$.

The residue of $X$ modulo $P$ has order $o=3$, since $X^3-1=(X+1)P$ and $X\not\equiv1\pmod P$. In characteristic two,
\[
 X^6=1+(X+1)^2P^2,\qquad X^{12}=1+(X+1)^4P^4.
\]
Thus $X$ has order $3$, $6$, and $12$ modulo $P$, $P^2$, and $P^3$, respectively. Indeed, its order modulo $P^2$ divides six but not three, and its order modulo $P^3$ is a multiple of six dividing twelve but is not six.

By Theorem~\ref{thm:linear}, every element of $D_k$ has cycle length $3\cdot2^{\lambda(k)}$, where $\lambda(k)=\lceil\log_2 k\rceil$. The calculation can be summarized as follows:
\[
\begin{array}{c|r|r|r}
\text{Set}&\text{States}&\text{Cycle length}&\text{Number of cycles}\\ \hline
\{0\}&1&1&1\\
D_1&3&3&1\\ D_2&12&6&2\\ D_3&48&12&4
\end{array}
\]
The last column is obtained by dividing the number of states by the common cycle length. It remains to choose one representative from each cycle.

\medskip\noindent\textbf{Step 2. Explicit CRL-list of the linear permutation.}
By Theorem~\ref{thm:linear}, the representatives in $D_k$ are obtained by multiplying representatives of the cosets of $\langle X\rangle$ in $R_k^\times$ by $P^{3-k}$; see \eqref{eq:linear}. We now evaluate the transversal formula \eqref{eq:transversal} directly. Here $q=p^s=2$, so $p=2$ and $s=1$. Since $d=\deg P=2$, we have $sd=2$ and $Q=q^d=p^{sd}=4$. Also $o=3$, so the only possible exponent of $\zeta_k$ is zero. By Lemma~\ref{lem:parameter}, the coefficient field of $R_k$ is
\[
 E_k=\{z\in R_k:z^4=z\}\cong\F_4.
\]
Since $4\geq k$ for $k=1,2,3$, we may take $N=1$ in the lifting formula of that lemma. Thus $\alpha_k=X^4\bmod P^k$ is the unique element of $E_k$ reducing to $X$ modulo $P$, and
\[
 E_k=\{0,1,\alpha_k,1+\alpha_k\}.
\]
In particular, $1,\alpha_k$ form an $\F_2$-basis of $E_k$. Unlike $\mathcal E$, which consists of polynomial representatives modulo $P$, $E_k$ is a subfield of $R_k$. Using $X^4=X+P+P^2$, we have
\[
\begin{aligned}
 E_1&=\{0,1,X,X+1\},\\
 E_2&=\{0,1,X+P,1+X+P\},\\
 E_3&=\{0,1,X+P+P^2,1+X+P+P^2\},
\end{aligned}
\]
where each set is interpreted in its corresponding quotient ring. For $k=2,3$, following Lemma~\ref{lem:parameter}, put $T_k=\alpha_k^{-1}X-1$ in $R_k$, so that $X=\alpha_k(1+T_k)$. In particular, using $X^2=P+X+1$ and characteristic two, we obtain
\[
 \alpha_kT_k=X-\alpha_k=X+X^4=P+P^2.
\]
For $k=2,3$, the only integer $j$ satisfying $1\leq j<k$ and $2\nmid j$ is $1$. Since $sd=2$, the basis index $i$ ranges over $1,2$, with $\beta_1=1$ and $\beta_2=\alpha_k$. Thus the admissible pairs in Lemma~\ref{lem:units} are $(1,1)$ and $(1,2)$. For $k=3$, no separate generator with $j=2$ is needed: in characteristic two,
\[
 (1+T_3)^2=1+T_3^2,\qquad (1+\alpha_3T_3)^2=1+\alpha_3^2T_3^2.
\]
Since $\{1,\alpha_3^2\}$ is also an $\F_2$-basis of $E_3$, these squares generate all principal units of the form $1+\gamma T_3^2$ with $\gamma\in E_3$. Omitting the factor indexed by $(1,1)$ as in Corollary~\ref{cor:principal-crl}, and noting that $a_1(k)=\lambda(k)$, we obtain the transversal
\[
 \mathcal T_k=\{w_k^c:0\leq c<2^{\lambda(k)}\},\qquad
 w_k=1+\alpha_k T_k=1+X+X^4.
\]
The preceding identity gives $w_2=1+P$ in $R_2$ and $w_3=1+P+P^2$ in $R_3$.

For $k=1$, the transversal is $\{1\}$, yielding the representative $P^2$.
The three elements of $D_1$ form the cycle
\[
 P^2\longmapsto XP^2\longmapsto (X+1)P^2\longmapsto P^2.
\]
For $k=2$, the formula gives the transversal $\{1,1+P\}$ in $R_2^\times$, yielding $P$ and $P+P^2$ in $D_2$. To illustrate the resulting cycles, successive multiplication by $X$, using $X^2=P+X+1$ and $P^3=0$, gives the two cycles in the following table:
\[
\begin{array}{c|l|l}
 j&L^j(P)&L^j(P+P^2)\\ \hline
0&P&P+P^2\\
1&XP&XP+XP^2\\
2&(X+1)P+P^2&(X+1)P+XP^2\\
3&P+(X+1)P^2&P+XP^2\\
4&XP+P^2&XP+(X+1)P^2\\
5&(X+1)P+(X+1)P^2&(X+1)P\\
6&P&P+P^2
\end{array}
\]
The first six entries in each column are distinct, and the two columns exhaust $D_2$. This illustrates the two representatives obtained from the transversal formula.

For $k=3$, the factor $P^{3-k}$ is $1$ and $\lambda(3)=2$. Theorem~\ref{thm:linear} therefore gives the four representatives $1,w_3,w_3^2,w_3^3$. Explicitly, using $P^3=0$,
\[
 w_3=1+P+P^2,\qquad w_3^2=1+P^2,\qquad w_3^3=1+P.
\]
Reordering these representatives, we obtain $1,1+P,1+P^2,1+P+P^2$. By Theorem~\ref{thm:linear}, they represent four distinct cycles of length twelve.

Including the fixed point zero, we obtain the complete CRL-list of $L$ in the following table:
\[
\begin{array}{c|l|c}
\text{Set}&\text{Representatives}&\text{Cycle length}\\ \hline
\{0\}&0&1\\
D_1&P^2&3\\
D_2&P,\ P+P^2&6\\
D_3&1,\ 1+P,\ 1+P^2,\ 1+P+P^2&12
\end{array}
\]
These representatives account for $1+3+2\cdot6+4\cdot12=64$ states. They provide the local CRL-list needed for the product construction in the next step.

\medskip\noindent\textbf{Step 3. Combination with the affine permutation.}
Now combine $L$ with the affine permutation $U_5$ of Example~\ref{ex:affine}. Write $A=\{0,Y^2,Y^4,Y^2+Y^4\}$ for its four representatives, each of length $8$. The product permutation is $(f,g)\mapsto(Xf,(1+Y)g+1)$ on $R_3\times\F_2[Y]/(Y^5)$. By Lemma~\ref{lem:product}, for each local pair $(a,r)$ of $L$ and each $b\in A$, the representatives are
\[
 (a,U_5^j(b)),\qquad 0\leq j<\gcd(r,8),
\]
all of length $\lcm(r,8)$. Indeed, after $n$ applications both coordinates return precisely when $r\mid n$ and $8\mid n$. The smallest such positive integer is $\lcm(r,8)$. Since there are $8r$ states in the Cartesian product of the two cycles, the number of cycles is $8r/\lcm(r,8)=\gcd(r,8)$. Since $U_5$ has four cycles of length $8$, each cycle of length $r$ of $L$ gives rise to $4\gcd(r,8)$ product cycles, each of length $\lcm(r,8)$. The resulting cycle lengths and multiplicities are summarized below.
\[
\begin{array}{c|r|r|r|r}
 r&\text{Local cycles of }L&\gcd(r,8)&\lcm(r,8)&\text{Product cycles}\\ \hline
1&1&1&8&4\\
3&1&1&24&4\\
6&2&2&24&16\\
12&4&4&24&64
\end{array}
\]
For instance, consider the cycles represented by $a=P$ and $b=0$, of lengths $6$ and $8$, respectively. Their Cartesian product contains $48$ states of the form $(L^i(P),U_5^j(0))$, where $0\leq i<6$ and $0\leq j<8$. Under the product permutation both indices advance by one, so their difference $j-i$ modulo $\gcd(6,8)=2$ is invariant. By Lemma~\ref{lem:product}, the two product cycles have representatives
\[
 (P,U_5^j(0)),\qquad j=0,1.
\]
Here the superscript denotes iteration, with $U_5^0$ the identity map. Since $U_5^0(0)=0$ and $U_5(0)=(1+Y)\cdot0+1=1$, the representatives are $(P,0)$ and $(P,1)$. Both cycles have length $\lcm(6,8)=24$, accounting for all $48$ states.

Similarly, choosing $a=1$ and $b=0$, with cycle lengths $12$ and $8$, gives $\gcd(12,8)=4$ product cycles of length $24$. Lemma~\ref{lem:product} gives representatives $(1,U_5^j(0))$ for $0\leq j<4$. In addition to the first two iterates above, we have
\[
 U_5^2(0)=U_5(1)=Y,\qquad U_5^3(0)=U_5(Y)=1+Y+Y^2.
\]
Hence the four representatives are
\[
 (1,0),\quad(1,1),\quad(1,Y),\quad(1,1+Y+Y^2).
\]
These examples show that a pair of local cycle representatives need not determine a single product cycle. The additional phase parameter in Lemma~\ref{lem:product} ensures that exactly one representative is obtained from each product cycle.

\medskip\noindent\textbf{Step 4. Complete CRL-list and comparison with the cycle type.}
Using the set $A$ defined in Step 3, we specialize Lemma~\ref{lem:product} to $r=1,3,6,12$. Since $\gcd(1,8)=\gcd(3,8)=1$, the phase parameter $j$ is necessarily zero for $r=1,3$, so $U_5^0(b)=b$ in the first two families. For $r=6,12$, we have $\gcd(6,8)=2$ and $\gcd(12,8)=4$, so the phase parameter ranges over $0\leq j<2$ and $0\leq j<4$, respectively. The complete CRL-list is therefore the union of the following four families:
\begin{align*}
 &\{((0,b),8):b\in A\},\\
 &\{((P^2,b),24):b\in A\},\\
 &\{((a,U_5^j(b)),24):a\in\{P,P(1+P)\},\ b\in A,\ 0\leq j<2\},\\
 &\{(((1+P)^i,U_5^j(b)),24):0\leq i,j<4,\ b\in A\}.
\end{align*}
For example, the first family consists of the four pairs $((0,0),8)$, $((0,Y^2),8)$, $((0,Y^4),8)$ and $((0,Y^2+Y^4),8)$. For the other families, all required second coordinates are given by
\begin{align*}
 U_5^0(b)&=b,\\
 U_5^1(b)&=(1+Y)b+1,\\
 U_5^2(b)&=(1+Y^2)b+Y,\\
 U_5^3(b)&=(1+Y+Y^2+Y^3)b+1+Y+Y^2,
\end{align*}
where the calculations are modulo $Y^5$. The iterates in these formulas can also be evaluated directly using $U_5^j(b)=(1+Y)^jb+\sum_{h=0}^{j-1}(1+Y)^h$ modulo $Y^5$, with the empty sum equal to zero. Hence the product has cycle type $x_8^4x_{24}^{84}$, and the represented lengths sum to $4\cdot8+84\cdot24=2048=2^{11}$. The cycle type can also be obtained from the Wei--Xu product $(x_1x_3x_6^2x_{12}^4)\WX x_8^4=x_8^4x_{24}^{84}$. It records only the multiplicities, whereas the displayed families identify an individual state in each of the $88$ cycles, without enumerating the orbits of all $2048$ states.
\end{example}

\section{Application to cascaded feedback shift registers}\label{sec:cascade}
We use the binary cascade convention of \cite[Proposition 2.4]{BMW}, writing the state of the second register first. Consider the cascaded connection $\operatorname{FSR}(f;g)$ of a periodic $n$-stage register $\operatorname{FSR}(f)$ into a periodic linear $m$-stage register $\operatorname{FSR}(g)$. Let $F$ and $G(x)=Mx$ be their respective transition permutations before connection, on $\F_2^n$ and $\F_2^m$. In the notation of \cite{BMW}, these are $\widetilde f$ and $\widetilde g$, respectively. Put $t=(0,\ldots,0,1)^T$ and let $\pi_1$ be projection onto the first coordinate. The cascade transition $H=\widetilde f\star\widetilde g$ is
\begin{equation}\label{eq:cascade}
 H(x,y)=(Mx+t\pi_1(y),F(y)).
\end{equation}
The cycle correspondence below also holds over any finite field when $F$ and $M$ are invertible.

For each state $y$, put $A_y(x)=Mx+t\pi_1(y)$. If $a$ has cycle length $\ell$ under $F$, the forward cycle product based at $a$ is
\[
 \Gamma_a=A_{F^{\ell-1}(a)}\circ\cdots\circ A_a.
\]
We use the usual function composition convention. Changing the starting point to $F(a)$ conjugates $\Gamma_a$ by $A_a$. The following construction implements the reduction in \cite[Remark 2.8 and Section 6]{BMW}, analogous to \cite[Section 3.1]{BPW}, using the explicit affine CRL-lists of Theorem~\ref{thm:main}.

\begin{theorem}\label{thm:cascade}
Let $F$ be a permutation of $\F_2^n$, let $M\in\operatorname{GL}_m(\F_2)$, and let $m,n\geq1$. Set $t=(0,\ldots,0,1)^T\in\F_2^m$ and let $\pi_1(y)$ denote the first coordinate of $y$. Consider the cascade permutation $H(x,y)=(Mx+t\pi_1(y),F(y))$ on $\F_2^m\times\F_2^n$. Let $\CRL(F)$ be a CRL-list of $F$. For each $(a,\ell)\in\CRL(F)$, define the affine forward cycle product
\begin{equation}\label{eq:return}
 \Gamma_a(x)=M^\ell x+\sum_{j=0}^{\ell-1}M^{\ell-1-j}t\pi_1(F^j(a)).
\end{equation}
For each such pair, construct a CRL-list $\CRL(\Gamma_a)$ by Theorem~\ref{thm:main}. Then a CRL-list of $H$ is
\[
 \bigcup_{(a,\ell)\in\CRL(F)}\{((b,a),\ell r):(b,r)\in\CRL(\Gamma_a)\}.
\]
\end{theorem}
\begin{proof}
The map $H$ is a permutation because $F$ and $M$ are invertible. Fix $(a,\ell)\in\CRL(F)$ and let $C$ be the cycle of $a$ under $F$. Iterating \eqref{eq:cascade} gives
\[
 H^j(x,a)=\left(M^jx+\sum_{i=0}^{j-1}M^{j-1-i}t\pi_1(F^i(a)),F^j(a)\right)
 \qquad(j\geq1).
\]
Taking $j=\ell$ gives $H^\ell(x,a)=(\Gamma_a(x),a)$ with $\Gamma_a$ as in \eqref{eq:return}. Its linear part $M^\ell$ is invertible, so Theorem~\ref{thm:main} constructs its CRL-list.

Every cycle of $H$ in $\F_2^m\times C$ meets the fiber $\F_2^m\times\{a\}$. Since $F^k(a)=a$ exactly when $\ell\mid k$, the identity
\[
 H^{j\ell}(b,a)=(\Gamma_a^j(b),a)\qquad(j\geq0)
\]
shows that the intersection of the cycle of $(b,a)$ with this fiber is $D\times\{a\}$, where $D$ is the cycle of $b$ under $\Gamma_a$. Thus the cycles of $\Gamma_a$ correspond bijectively to the cycles of $H$ in $\F_2^m\times C$. If $b$ has cycle length $r$ under $\Gamma_a$, then $H^k(b,a)=(b,a)$ for positive $k$ precisely when $k=\ell j$ with $r\mid j$. The cycle length of $(b,a)$ is therefore $\ell r$. This is the representative-level form of the blow-up construction in \cite[Remark 2.8]{BMW}.

Consequently, each pair $(b,r)\in\CRL(\Gamma_a)$ supplies exactly one pair $((b,a),\ell r)$ for the cascaded FSR. Taking the union over the disjoint cycles $C$ of $F$ proves the formula.
\end{proof}

\subsection{Explicit cycle representatives for de Bruijn cascades}\label{subsec:debruijn}
Suppose that the first register generates a binary de Bruijn sequence of order $n\geq1$, so that its transition permutation $F$ consists of a single cycle of length $N=2^n$. Choose $a=0\in\F_2^n$ and put $s_j=\pi_1(F^j(a))$ for $0\leq j<N$. Define the reversed sequence polynomial
\[
 S(X)=\sum_{j=0}^{N-1}s_jX^{N-1-j}.
\]
Let $g_0(X)=\det(XI-M)$ be the characteristic polynomial of the second register, to distinguish it from its feedback function $g$. The vector $t$ is cyclic for the shift-register matrix $M$: for $0\leq i<m$, the vector $M^it$ has its first nonzero coordinate at position $m-i$, with value one. Thus $u\mapsto u(M)t$ identifies $R=\F_2[X]/(g_0)$ with the state space of the second register. Since $M$ is invertible over $\F_2$, we have $g_0(0)=\det(M)=1$.

\begin{corollary}\label{cor:db-return}
Under this identification, the forward cycle product (as in \cite[Lemma 4.2]{BMW}) is
\[
 \Gamma(u)=X^Nu+S(X)\pmod{g_0(X)}.
\]
If $\mathcal L$ is a CRL-list of $\Gamma$ on $R$, then a CRL-list of the cascaded FSR is
\[
 \{((b(M)t,a),Nr):(b,r)\in\mathcal L\}.
\]
In particular, every cycle length of the cascaded FSR is divisible by $N$.
\end{corollary}
\begin{proof}
The CRL-list of $F$ is $\{(a,N)\}$. Substitution into \eqref{eq:return} gives the affine permutation $x\mapsto M^Nx+S(M)t$. The cyclic-vector identification and Theorem~\ref{thm:cascade} give the result. The list $\mathcal L$ may be obtained by applying Theorem~\ref{thm:main} to the affine forward cycle product.
\end{proof}

By \cite[Theorem 4.1]{BMW}, a cascade of two binary FSRs cannot consist of a single cycle unless $m=n=1$, even without the assumption that the second register is linear. In our setting, when $m=n=1$, the first register generates the sequence $01$ up to cyclic shift, and $M=(1)$. Hence the forward cycle product is $\Gamma_a(x)=x+0+1=x+1$. Since $\Gamma_a$ consists of a single cycle of length two, Corollary~\ref{cor:db-return} gives a single cascade cycle of length four.

The cycle types in this setting were determined in \cite[Theorem 4.5]{BMW}. See also \cite{CGW} for an approach based on systems of linear equations. Our purpose here is to illustrate how the explicit affine CRL-list construction refines these cycle counts by specifying actual representatives. In the primitive case, the representative formulas simplify considerably.

\begin{corollary}\label{cor:db-primitive}
If $g_0$ is primitive of degree $m\geq2$, the cascaded FSR has exactly two cycles, of lengths $N$ and $N(2^m-1)$. Put
\[
 w=(I-M^N)^{-1}S(M)t.
\]
For any nonzero $u\in\F_2^m$, a CRL-list is
\[
 \{((w,a),N),\ ((w+u,a),N(2^m-1))\}.
\]
\end{corollary}
\begin{proof}
Since $N=2^n$ and $g_0(X)$ is irreducible of degree $m\geq2$, we have
\[
 \gcd(g_0(X),X^N-1)=\gcd(g_0(X),(X-1)^N)=1.
\]
By B\'ezout's identity and the Cayley--Hamilton theorem, $I-M^N$ is invertible. Hence the fixed-point equation $\Gamma_a(w)=w$, equivalently
\[
 (I-M^N)w=S(M)t,
\]
has the unique solution $w=(I-M^N)^{-1}S(M)t$. Moreover, for every $u\in\F_2^m$,
\[
 \Gamma_a(w+u)=M^Nw+S(M)t+M^Nu=w+M^Nu.
\]
Thus translation by $w$ conjugates $\Gamma_a$ to the linear permutation $u\mapsto M^Nu$. Under the cyclic-vector identification, $M$ corresponds to multiplication by a primitive element of $\F_{2^m}$. Since $\gcd(N,2^m-1)=1$, its $N$th power is also primitive. Therefore $M^N$ fixes zero and acts transitively on the nonzero vectors. Corollary~\ref{cor:db-return} gives the stated list.
\end{proof}

\begin{example}\label{ex:cascade-small}\label{ex:db-two-stage}
Consider the two-stage first register with transition
$F(y_0,y_1)=(y_1,y_0+1)$ over $\F_2$. Its single cycle is
\[
 (0,0)\longmapsto(0,1)\longmapsto(1,1)
 \longmapsto(1,0)\longmapsto(0,0).
\]
Put $a=(0,0)$. The successive output symbols are $0,0,1,1$, so
$N=4$ and $S(X)=X+1$. For each choice of the second register below,
\eqref{eq:return} gives the forward cycle product
\[
 \Gamma_a(x)=M^4x+(M+I)t.
\]
We construct a CRL-list of the cascaded FSR from that of $\Gamma_a$ using
Theorem~\ref{thm:cascade}. Vectors are written as ordered tuples.

\medskip\noindent\textbf{(i)} Let $M=(1)$ and $t=(1)$. Then
$\Gamma_a(x)=x$, so its CRL-list is $\{(0,1),(1,1)\}$. The CRL-list of the cascaded FSR is
\[
 \{((0,a),4),\ ((1,a),4)\}.
\]

\medskip\noindent\textbf{(ii)} Let
\[
 M=\begin{pmatrix}0&1\\1&0\end{pmatrix},\qquad t=(0,1)^T.
\]
Here $g_0(X)=(X-1)^2$ and $M^2=I$. Thus
$\Gamma_a(x)=x+(1,1)^T$, with cycles
\[
 (0,0)\longmapsto(1,1)\longmapsto(0,0),\qquad
 (0,1)\longmapsto(1,0)\longmapsto(0,1).
\]
The CRL-list of the cascaded FSR is
\[
 \{(((0,0),a),8),\ (((0,1),a),8)\}.
\]

\medskip\noindent\textbf{(iii)} Let
\[
 M=\begin{pmatrix}0&1\\1&1\end{pmatrix},\qquad t=(0,1)^T.
\]
Here $g_0(X)=X^2+X+1$ is primitive and $M^3=I$. Thus
$\Gamma_a(x)=Mx+(1,0)^T$. It fixes $(0,1)$ and has the cycle
\[
 (0,0)\longmapsto(1,0)\longmapsto(1,1)\longmapsto(0,0).
\]
The CRL-list of the cascaded FSR is
\[
 \{(((0,1),a),4),\ (((0,0),a),12)\}.
\]
The following table illustrates the correspondence between the cycles of
$\Gamma_a$ and those of $H$. Here $b$ is a cycle representative of
$\Gamma_a$, and the third column lists the successive iterates of $b$
under $\Gamma_a$, including the final return to $b$. The last column
gives the length of the corresponding cycle of $H$ with representative
$(b,a)$.
\[
\begin{array}{c|c|c|c}
\text{Case}&\text{Representative }b&\text{Iterates under }\Gamma_a&\text{Cycle length of }(b,a)\\ \hline
(i)&0&0,0&4\\
(i)&1&1,1&4\\
(ii)&(0,0)&(0,0),(1,1),(0,0)&8\\
(ii)&(0,1)&(0,1),(1,0),(0,1)&8\\
(iii)&(0,1)&(0,1),(0,1)&4\\
(iii)&(0,0)&(0,0),(1,0),(1,1),(0,0)&12
\end{array}
\]
The cycle lengths sum to eight in (i) and sixteen in (ii) and (iii),
accounting for all states of the cascaded FSR in each case. The cycle types are
$x_4^2$, $x_8^2$ and $x_4x_{12}$, respectively; the CRL-lists additionally
specify an initial state for every cycle.
\end{example}

\section{Conclusion}
We have constructed explicit cycle representative--length lists for arbitrary affine permutations of finite-dimensional vector spaces over finite fields, answering Problem 6.1 of \cite{BMW}. Starting from the established primary-block reduction for affine cycle types, we exploit the multiplicative structure of truncated polynomial rings to construct exactly one representative of each cycle together with its length.

For linear primary blocks, the choice of a suitable ring parameter separates multiplication by $X$ into multiplication on the coefficient field and on the principal unit group. For fixed-point-free affine blocks, increasing the truncation exponent by one transforms the affine action into multiplication on a principal unit group. An explicit decomposition of principal units into cyclic groups thus provides a common method for constructing representatives in both cases. Combining the local lists by retaining the relative phases of the component cycles gives a representative-level refinement of the Wei--Xu product and yields a CRL-list for the original affine permutation. This construction supplements the established affine cycle-type formulas of \cite{BW,Frip} with explicit representatives.

Applied to the forward cycle products of cascaded FSRs with a linear second register, our construction gives a set of initial states, one for each cycle of the cascaded FSR, together with the corresponding cycle lengths, provided that a CRL-list of the first register is available. In particular, when the first register generates a de Bruijn sequence, it supplements the cycle-type formulas of \cite[Theorem 4.5]{BMW} with explicit cycle representatives. Our emphasis is on explicit formulas for cycle representatives and their lengths rather than computational complexity bounds, since the number of cycles may grow exponentially with the dimension of the state space.

\section*{Acknowledgments}
The author gratefully acknowledges the support of the Natural Sciences and Engineering Research Council of Canada (NSERC) through Discovery Grant RGPIN-2023-04673.

\end{document}